\documentclass[10pt]{amsart}
\usepackage{graphicx}
\usepackage{amsmath,amscd,amsthm,amsxtra,stackrel}
\usepackage{epsfig,graphics,color,colortbl}
\usepackage{amssymb,latexsym}
\usepackage{mathrsfs}
\usepackage{bm}
\usepackage[poly,all]{xy}
\usepackage{hyperref}
\usepackage{tikz}
\usepackage[draft]{todonotes}
\usepackage{upgreek}

\newtheorem{thm}{\bf Theorem}[section]

\newtheorem{prop}[thm]{\bf Proposition}

\newtheorem{lem}[thm]{\bf Lemma}
\newtheorem{rem}[thm]{\bf Remark}
\newtheorem{ex}[thm]{\bf Example}

\numberwithin{equation}{section}

\newcommand{\al}{\alpha}
\newcommand{\bbC}{\mathbb C}
\newcommand{\bbZ}{\mathbb Z}
\newcommand{\be}{\begin{enumerate}}
\newcommand{\cd}{\cdots}

\newcommand{\ee}{\end{enumerate}}

\newcommand{\geh}{\mathfrak{g}}
\newcommand{\la}{\lambda}
\newcommand{\ot}{\otimes}
\newcommand\ovl{\overline}
\newcommand{\pair}[1]{\langle{#1}\rangle}
\newcommand{\q}{\quad}
\newcommand{\set}[2]{\left\{#1\,\vert\,#2\right\}}
\newcommand{\seteq}{\mathbin{:=}}
\newcommand{\UD}{\mathcal{UD}}
\newcommand{\veps}{\varepsilon}
\newcommand{\vphi}{\varphi}
\newcommand{\wt}{\mathrm{wt}}
\newcommand\xb{\overline{x}}

\newcommand{\RushShiFigureFour}[1][]{%
\begin{tikzpicture}[x=1bp,y=-1bp,line cap=round,line join=round,#1]
  \draw[line width=0.200bp] (12.270,55.089) -- (20.270,55.089);
  \draw[line width=0.200bp] (36.270,55.089) -- (44.270,55.089);
  \draw[line width=0.200bp] (60.270,55.089) -- (68.270,55.089);
  \draw[line width=0.200bp] (121.211,10.728) -- (126.821,16.431);
  \draw[line width=0.200bp] (138.045,27.836) -- (143.655,33.538);
  \draw[line width=0.200bp] (154.877,44.942) -- (160.489,50.644);
  \draw[line width=0.200bp] (223.251,11.351) -- (228.972,16.943);
  \draw[line width=0.200bp] (240.416,28.125) -- (246.139,33.717);
  \draw[line width=0.200bp] (211.938,11.483) -- (206.347,17.205);
  \draw[line width=0.200bp] (229.104,28.256) -- (223.513,33.978);
  \draw[line width=0.200bp] (246.269,45.029) -- (240.679,50.752);
  \draw[line width=0.200bp] (206.477,28.518) -- (212.200,34.109);
  \draw[line width=0.200bp] (223.643,45.290) -- (229.364,50.881);
  \draw[line width=0.200bp] (329.797,27.852) -- (324.116,33.483);
  \draw[line width=0.200bp] (312.751,44.747) -- (307.070,50.378);
  \draw[line width=0.200bp] (329.848,16.538) -- (324.216,10.856);
  \draw[line width=0.200bp] (312.802,33.433) -- (307.170,27.751);
  \draw[line width=0.200bp] (295.755,50.328) -- (290.124,44.647);
  \draw[line width=0.200bp] (312.902,10.806) -- (307.221,16.438);
  \draw[line width=0.200bp] (295.856,27.701) -- (290.175,33.332);
  \draw[line width=0.200bp] (378.261,49.466) -- (384.134,44.034);
  \draw[line width=0.200bp] (395.880,33.170) -- (401.752,27.738);
  \draw[line width=0.200bp] (413.500,16.875) -- (419.372,11.442);
  \node[inner sep=0pt,outer sep=0pt,font=\fontsize{7.41bp}{8.89bp}\selectfont] (f4n1) at (4.305,54.995) {$1$};
  \node[inner sep=0pt,outer sep=0pt,font=\fontsize{7.41bp}{8.89bp}\selectfont] (f4n2) at (28.425,54.995) {$2$};
  \node[inner sep=0pt,outer sep=0pt,font=\fontsize{7.69bp}{9.22bp}\selectfont] (f4n3) at (52.140,55.085) {$3$};
  \node[inner sep=0pt,outer sep=0pt,font=\fontsize{7.55bp}{9.06bp}\selectfont] (f4n4) at (76.125,54.950) {$4$};
  \node[inner sep=0pt,outer sep=0pt,font=\fontsize{7.52bp}{9.02bp}\selectfont] (f4n5) at (115.620,5.160) {$4_{1}$};
  \node[inner sep=0pt,outer sep=0pt,font=\fontsize{7.52bp}{9.02bp}\selectfont] (f4n6) at (132.540,22.260) {$3_{2}$};
  \node[inner sep=0pt,outer sep=0pt,font=\fontsize{7.52bp}{9.02bp}\selectfont] (f4n7) at (149.370,39.315) {$2_{3}$};
  \node[inner sep=0pt,outer sep=0pt,font=\fontsize{7.52bp}{9.02bp}\selectfont] (f4n8) at (166.245,56.460) {$1_{4}$};
  \node[inner sep=0pt,outer sep=0pt,font=\fontsize{7.52bp}{9.02bp}\selectfont] (f4n9) at (202.090,22.425) {$3_{1}$};
  \node[inner sep=0pt,outer sep=0pt,font=\fontsize{7.52bp}{9.02bp}\selectfont] (f4n10) at (218.920,5.280) {$6_{2}$};
  \node[inner sep=0pt,outer sep=0pt,font=\fontsize{7.52bp}{9.02bp}\selectfont] (f4n11) at (219.370,39.210) {$2_{2}$};
  \node[inner sep=0pt,outer sep=0pt,font=\fontsize{7.52bp}{9.02bp}\selectfont] (f4n12) at (236.110,21.975) {$5_{3}$};
  \node[inner sep=0pt,outer sep=0pt,font=\fontsize{7.52bp}{9.02bp}\selectfont] (f4n13) at (236.515,55.905) {$1_{3}$};
  \node[inner sep=0pt,outer sep=0pt,font=\fontsize{7.52bp}{9.02bp}\selectfont] (f4n14) at (253.345,38.805) {$4_{4}$};
  \node[inner sep=0pt,outer sep=0pt,font=\fontsize{7.52bp}{9.02bp}\selectfont] (f4n15) at (318.540,5.115) {$6_{3}$};
  \node[inner sep=0pt,outer sep=0pt,font=\fontsize{7.52bp}{9.02bp}\selectfont] (f4n16) at (335.505,22.170) {$5_{4}$};
  \node[inner sep=0pt,outer sep=0pt,font=\fontsize{7.52bp}{9.02bp}\selectfont] (f4n17) at (301.530,22.080) {$4_{2}$};
  \node[inner sep=0pt,outer sep=0pt,font=\fontsize{7.52bp}{9.02bp}\selectfont] (f4n18) at (318.405,39.045) {$3_{3}$};
  \node[inner sep=0pt,outer sep=0pt,font=\fontsize{7.52bp}{9.02bp}\selectfont] (f4n19) at (284.340,38.910) {$2_{1}$};
  \node[inner sep=0pt,outer sep=0pt,font=\fontsize{7.52bp}{9.02bp}\selectfont] (f4n20) at (301.350,56.010) {$1_{2}$};
  \node[inner sep=0pt,outer sep=0pt,font=\fontsize{7.52bp}{9.02bp}\selectfont] (f4n21) at (372.190,55.150) {$1_{1}$};
  \node[inner sep=0pt,outer sep=0pt,font=\fontsize{7.52bp}{9.02bp}\selectfont] (f4n22) at (389.920,38.860) {$2_{2}$};
  \node[inner sep=0pt,outer sep=0pt,font=\fontsize{7.52bp}{9.02bp}\selectfont] (f4n23) at (407.560,22.525) {$3_{3}$};
  \node[inner sep=0pt,outer sep=0pt,font=\fontsize{7.52bp}{9.02bp}\selectfont] (f4n24) at (425.245,6.280) {$4_{4}$};
  \node[anchor=base west,inner sep=0pt,font=\fontsize{9}{11}\selectfont] at (35.590,73.050) {(a)};
  \node[anchor=base west,inner sep=0pt,font=\fontsize{9}{11}\selectfont] at (134.350,73.050) {(b)};
  \node[anchor=base west,inner sep=0pt,font=\fontsize{9}{11}\selectfont] at (222.190,73.050) {(c)};
  \node[anchor=base west,inner sep=0pt,font=\fontsize{9}{11}\selectfont] at (304.030,73.050) {(d)};
  \node[anchor=base west,inner sep=0pt,font=\fontsize{9}{11}\selectfont] at (394.030,73.050) {(e)};
\end{tikzpicture}%
}

\newcommand{\RushShiFigureSix}[1][]{%
\begin{tikzpicture}[x=1bp,y=-1bp,line cap=round,line join=round,#1]
  \draw[line width=0.240bp] (111.216,168.695) -- (101.616,168.695);
  \draw[line width=0.240bp] (82.416,168.695) -- (72.816,168.695);
  \draw[line width=0.240bp] (53.616,168.695) -- (44.016,168.695);
  \draw[line width=0.240bp] (111.216,170.062) -- (101.616,170.062);
  \draw[line width=0.240bp] (24.816,168.695) -- (15.216,168.695);
  \draw[line width=0.240bp] (104.741,167.018) -- (107.352,169.256) (107.228,169.256) -- (104.741,171.244);
  \draw[line width=0.240bp] (250.656,161.806) -- (243.923,154.961);
  \draw[line width=0.240bp] (230.459,141.275) -- (223.726,134.432);
  \draw[line width=0.240bp] (210.262,120.744) -- (203.529,113.900);
  \draw[line width=0.240bp] (190.064,100.214) -- (183.331,93.370);
  \draw[line width=0.240bp] (183.442,79.793) -- (190.286,73.062);
  \draw[line width=0.240bp] (203.973,59.597) -- (210.816,52.864);
  \draw[line width=0.240bp] (224.503,39.399) -- (231.347,32.666);
  \draw[line width=0.240bp] (245.034,19.202) -- (251.878,12.470);
  \node[inner sep=0pt,outer sep=0pt,font=\fontsize{8.89bp}{10.67bp}\selectfont] (f6n1) at (120.774,168.582) {$5$};
  \node[inner sep=0pt,outer sep=0pt,font=\fontsize{8.89bp}{10.67bp}\selectfont] (f6n2) at (91.830,168.582) {$4$};
  \node[inner sep=0pt,outer sep=0pt,font=\fontsize{9.22bp}{11.07bp}\selectfont] (f6n3) at (63.372,168.690) {$3$};
  \node[inner sep=0pt,outer sep=0pt,font=\fontsize{9.06bp}{10.87bp}\selectfont] (f6n4) at (34.590,168.528) {$2$};
  \node[inner sep=0pt,outer sep=0pt,font=\fontsize{9.22bp}{11.07bp}\selectfont] (f6n5) at (4.566,168.474) {$1$};
  \node[inner sep=0pt,outer sep=0pt,font=\fontsize{9.02bp}{10.83bp}\selectfont] (f6n6) at (258.606,168.456) {$1_{1}$};
  \node[inner sep=0pt,outer sep=0pt,font=\fontsize{9.02bp}{10.83bp}\selectfont] (f6n7) at (238.464,147.990) {$2_{2}$};
  \node[inner sep=0pt,outer sep=0pt,font=\fontsize{9.02bp}{10.83bp}\selectfont] (f6n8) at (218.214,127.416) {$3_{3}$};
  \node[inner sep=0pt,outer sep=0pt,font=\fontsize{9.02bp}{10.83bp}\selectfont] (f6n9) at (198.018,106.950) {$4_{4}$};
  \node[inner sep=0pt,outer sep=0pt,font=\fontsize{9.02bp}{10.83bp}\selectfont] (f6n10) at (177.714,86.430) {$5_{5}$};
  \node[inner sep=0pt,outer sep=0pt,font=\fontsize{9.02bp}{10.83bp}\selectfont] (f6n11) at (198.396,66.234) {$6_{4}$};
  \node[inner sep=0pt,outer sep=0pt,font=\fontsize{9.02bp}{10.83bp}\selectfont] (f6n12) at (218.916,45.984) {$7_{3}$};
  \node[inner sep=0pt,outer sep=0pt,font=\fontsize{9.02bp}{10.83bp}\selectfont] (f6n13) at (239.490,25.842) {$8_{2}$};
  \node[inner sep=0pt,outer sep=0pt,font=\fontsize{9.02bp}{10.83bp}\selectfont] (f6n14) at (259.956,5.592) {$9_{1}$};
  \node[anchor=base west,inner sep=0pt,font=\fontsize{9}{11}\selectfont] at (58.044,186.456) {(a)};
  \node[anchor=base west,inner sep=0pt,font=\fontsize{9}{11}\selectfont] at (215.124,186.456) {(b)};
\end{tikzpicture}%
}

\newcommand{\RushShiFigureFive}[1][]{%
\begin{tikzpicture}[x=1bp,y=-1bp,line cap=round,line join=round,#1]
  \draw[line width=0.240bp] (81.192,127.247) -- (71.592,127.247);
  \draw[line width=0.240bp] (52.392,127.247) -- (42.791,127.247);
  \draw[line width=0.240bp] (23.593,127.247) -- (13.992,127.247);
  \draw[line width=0.240bp] (81.192,128.614) -- (71.592,128.614);
  \draw[line width=0.240bp] (77.328,125.694) -- (74.718,127.932) (74.842,127.932) -- (77.328,129.920);
  \draw[line width=0.240bp] (155.308,12.449) -- (162.111,19.223);
  \draw[line width=0.240bp] (175.718,32.769) -- (182.521,39.542);
  \draw[line width=0.240bp] (196.127,53.089) -- (202.929,59.862);
  \draw[line width=0.240bp] (162.141,32.798) -- (155.368,39.602);
  \draw[line width=0.240bp] (182.550,53.119) -- (175.777,59.921);
  \draw[line width=0.240bp] (202.960,73.439) -- (196.187,80.242);
  \draw[line width=0.240bp] (155.398,53.178) -- (162.200,59.952);
  \draw[line width=0.240bp] (175.807,73.498) -- (182.610,80.271);
  \draw[line width=0.240bp] (162.230,73.528) -- (155.457,80.331);
  \draw[line width=0.240bp] (182.639,93.847) -- (175.867,100.650);
  \draw[line width=0.240bp] (155.487,93.907) -- (162.290,100.679);
  \draw[line width=0.240bp] (162.320,114.257) -- (155.547,121.060);
  \node[inner sep=0pt,outer sep=0pt,font=\fontsize{8.89bp}{10.67bp}\selectfont] (f5n1) at (90.750,127.134) {$4$};
  \node[inner sep=0pt,outer sep=0pt,font=\fontsize{8.89bp}{10.67bp}\selectfont] (f5n2) at (61.806,127.134) {$3$};
  \node[inner sep=0pt,outer sep=0pt,font=\fontsize{9.22bp}{11.07bp}\selectfont] (f5n3) at (33.348,127.242) {$2$};
  \node[inner sep=0pt,outer sep=0pt,font=\fontsize{9.06bp}{10.87bp}\selectfont] (f5n4) at (4.566,127.080) {$1$};
  \node[inner sep=0pt,outer sep=0pt,font=\fontsize{9.02bp}{10.83bp}\selectfont] (f5n5) at (149.424,5.538) {$10_{4}$};
  \node[inner sep=0pt,outer sep=0pt,font=\fontsize{9.02bp}{10.83bp}\selectfont] (f5n6) at (149.532,46.254) {$8_{4}$};
  \node[inner sep=0pt,outer sep=0pt,font=\fontsize{9.02bp}{10.83bp}\selectfont] (f5n7) at (149.640,86.970) {$5_{4}$};
  \node[inner sep=0pt,outer sep=0pt,font=\fontsize{9.02bp}{10.83bp}\selectfont] (f5n8) at (149.748,127.686) {$1_{4}$};
  \node[inner sep=0pt,outer sep=0pt,font=\fontsize{9.02bp}{10.83bp}\selectfont] (f5n9) at (169.944,25.842) {$9_{3}$};
  \node[inner sep=0pt,outer sep=0pt,font=\fontsize{9.02bp}{10.83bp}\selectfont] (f5n10) at (170.052,66.558) {$6_{3}$};
  \node[inner sep=0pt,outer sep=0pt,font=\fontsize{9.02bp}{10.83bp}\selectfont] (f5n11) at (170.160,107.274) {$2_{3}$};
  \node[inner sep=0pt,outer sep=0pt,font=\fontsize{9.02bp}{10.83bp}\selectfont] (f5n12) at (190.356,46.092) {$7_{2}$};
  \node[inner sep=0pt,outer sep=0pt,font=\fontsize{9.02bp}{10.83bp}\selectfont] (f5n13) at (190.464,86.808) {$3_{2}$};
  \node[inner sep=0pt,outer sep=0pt,font=\fontsize{9.02bp}{10.83bp}\selectfont] (f5n14) at (210.822,66.450) {$4_{1}$};
  \node[anchor=base west,inner sep=0pt,font=\fontsize{9}{11}\selectfont] at (42.684,145.608) {(a)};
  \node[anchor=base west,inner sep=0pt,font=\fontsize{9}{11}\selectfont] at (171.924,145.608) {(b)};
\end{tikzpicture}%
}

\newcommand{\RushShiFigureSeven}[1][]{%
\begin{tikzpicture}[x=1bp,y=-1bp,line cap=round,line join=round,#1]
  \draw[line width=0.200bp] (66.507,76.944) -- (58.506,84.944);
  \draw[line width=0.200bp] (66.507,103.322) -- (58.506,95.321);
  \draw[line width=0.200bp] (43.986,89.689) -- (35.986,89.689);
  \draw[line width=0.200bp] (19.986,89.689) -- (11.986,89.689);
  \draw[line width=0.200bp] (305.434,11.332) -- (311.095,16.985);
  \draw[line width=0.200bp] (322.417,28.291) -- (328.078,33.944);
  \draw[line width=0.200bp] (339.400,45.249) -- (345.061,50.901);
  \draw[line width=0.200bp] (311.103,28.299) -- (305.451,33.960);
  \draw[line width=0.200bp] (328.086,45.258) -- (322.433,50.919);
  \draw[line width=0.200bp] (345.069,62.215) -- (339.417,67.876);
  \draw[line width=0.200bp] (305.460,45.274) -- (311.120,50.926);
  \draw[line width=0.200bp] (322.442,62.231) -- (328.103,67.885);
  \draw[line width=0.200bp] (311.128,62.240) -- (305.476,67.901);
  \draw[line width=0.200bp] (322.459,84.859) -- (328.111,79.198);
  \draw[line width=0.200bp] (305.484,79.215) -- (311.145,84.867);
  \draw[line width=0.200bp] (311.153,96.181) -- (305.500,101.842);
  \draw[line width=0.200bp] (207.434,14.332) -- (213.095,19.985);
  \draw[line width=0.200bp] (224.417,31.291) -- (230.078,36.944);
  \draw[line width=0.200bp] (241.400,48.249) -- (247.061,53.901);
  \draw[line width=0.200bp] (213.103,31.299) -- (207.451,36.960);
  \draw[line width=0.200bp] (230.086,48.258) -- (224.433,53.919);
  \draw[line width=0.200bp] (247.069,65.215) -- (241.416,70.876);
  \draw[line width=0.200bp] (207.459,48.274) -- (213.120,53.926);
  \draw[line width=0.200bp] (224.442,65.231) -- (230.103,70.885);
  \draw[line width=0.200bp] (213.127,65.240) -- (207.475,70.901);
  \draw[line width=0.200bp] (224.459,87.859) -- (230.111,82.198);
  \draw[line width=0.200bp] (207.484,82.215) -- (213.145,87.867);
  \draw[line width=0.200bp] (213.153,99.181) -- (207.500,104.842);
  \draw[line width=0.200bp] (105.836,11.330) -- (111.509,16.970);
  \draw[line width=0.200bp] (122.855,28.249) -- (128.530,33.890);
  \draw[line width=0.200bp] (139.877,45.169) -- (145.550,50.810);
  \draw[line width=0.200bp] (128.563,45.204) -- (122.923,50.878);
  \draw[line width=0.200bp] (145.584,62.124) -- (139.944,67.797);
  \draw[line width=0.200bp] (122.956,62.191) -- (128.630,67.831);
  \draw[line width=0.200bp] (139.977,79.111) -- (145.651,84.752);
  \draw[line width=0.200bp] (156.998,96.031) -- (162.671,101.671);
  \node[inner sep=0pt,outer sep=0pt,font=\fontsize{7.41bp}{8.89bp}\selectfont] (f7n1) at (72.255,71.585) {$5$};
  \node[inner sep=0pt,outer sep=0pt,font=\fontsize{7.41bp}{8.89bp}\selectfont] (f7n2) at (71.895,108.035) {$4$};
  \node[inner sep=0pt,outer sep=0pt,font=\fontsize{7.69bp}{9.22bp}\selectfont] (f7n3) at (52.590,89.765) {$3$};
  \node[inner sep=0pt,outer sep=0pt,font=\fontsize{7.55bp}{9.06bp}\selectfont] (f7n4) at (28.605,89.630) {$2$};
  \node[inner sep=0pt,outer sep=0pt,font=\fontsize{7.69bp}{9.22bp}\selectfont] (f7n5) at (4.305,89.765) {$1$};
  \node[inner sep=0pt,outer sep=0pt,font=\fontsize{7.52bp}{9.02bp}\selectfont] (f7n6) at (300.720,5.140) {$10_{5}$};
  \node[inner sep=0pt,outer sep=0pt,font=\fontsize{7.52bp}{9.02bp}\selectfont] (f7n7) at (300.810,39.160) {$8_{4}$};
  \node[inner sep=0pt,outer sep=0pt,font=\fontsize{7.52bp}{9.02bp}\selectfont] (f7n8) at (300.765,73.090) {$5_{5}$};
  \node[inner sep=0pt,outer sep=0pt,font=\fontsize{7.52bp}{9.02bp}\selectfont] (f7n9) at (300.900,107.020) {$1_{4}$};
  \node[inner sep=0pt,outer sep=0pt,font=\fontsize{7.52bp}{9.02bp}\selectfont] (f7n10) at (317.820,89.965) {$2_{3}$};
  \node[inner sep=0pt,outer sep=0pt,font=\fontsize{7.52bp}{9.02bp}\selectfont] (f7n11) at (317.820,56.035) {$6_{3}$};
  \node[inner sep=0pt,outer sep=0pt,font=\fontsize{7.52bp}{9.02bp}\selectfont] (f7n12) at (317.820,22.105) {$9_{3}$};
  \node[inner sep=0pt,outer sep=0pt,font=\fontsize{7.52bp}{9.02bp}\selectfont] (f7n13) at (334.875,73.000) {$3_{2}$};
  \node[inner sep=0pt,outer sep=0pt,font=\fontsize{7.52bp}{9.02bp}\selectfont] (f7n14) at (334.830,39.070) {$7_{2}$};
  \node[inner sep=0pt,outer sep=0pt,font=\fontsize{7.52bp}{9.02bp}\selectfont] (f7n15) at (351.750,56.035) {$4_{1}$};
  \node[inner sep=0pt,outer sep=0pt,font=\fontsize{7.52bp}{9.02bp}\selectfont] (f7n16) at (202.810,8.140) {$10_{4}$};
  \node[inner sep=0pt,outer sep=0pt,font=\fontsize{7.52bp}{9.02bp}\selectfont] (f7n17) at (202.720,42.160) {$8_{5}$};
  \node[inner sep=0pt,outer sep=0pt,font=\fontsize{7.52bp}{9.02bp}\selectfont] (f7n18) at (202.855,76.090) {$5_{4}$};
  \node[inner sep=0pt,outer sep=0pt,font=\fontsize{7.52bp}{9.02bp}\selectfont] (f7n19) at (202.810,110.020) {$1_{5}$};
  \node[inner sep=0pt,outer sep=0pt,font=\fontsize{7.52bp}{9.02bp}\selectfont] (f7n20) at (219.820,92.965) {$2_{3}$};
  \node[inner sep=0pt,outer sep=0pt,font=\fontsize{7.52bp}{9.02bp}\selectfont] (f7n21) at (219.820,59.035) {$6_{3}$};
  \node[inner sep=0pt,outer sep=0pt,font=\fontsize{7.52bp}{9.02bp}\selectfont] (f7n22) at (219.820,25.105) {$9_{3}$};
  \node[inner sep=0pt,outer sep=0pt,font=\fontsize{7.52bp}{9.02bp}\selectfont] (f7n23) at (236.875,76.000) {$3_{2}$};
  \node[inner sep=0pt,outer sep=0pt,font=\fontsize{7.52bp}{9.02bp}\selectfont] (f7n24) at (236.830,42.070) {$7_{2}$};
  \node[inner sep=0pt,outer sep=0pt,font=\fontsize{7.52bp}{9.02bp}\selectfont] (f7n25) at (253.750,59.035) {$4_{1}$};
  \node[inner sep=0pt,outer sep=0pt,font=\fontsize{7.52bp}{9.02bp}\selectfont] (f7n26) at (100.820,5.115) {$8_{1}$};
  \node[inner sep=0pt,outer sep=0pt,font=\fontsize{7.52bp}{9.02bp}\selectfont] (f7n27) at (117.875,22.080) {$7_{2}$};
  \node[inner sep=0pt,outer sep=0pt,font=\fontsize{7.52bp}{9.02bp}\selectfont] (f7n28) at (134.840,38.955) {$6_{3}$};
  \node[inner sep=0pt,outer sep=0pt,font=\fontsize{7.52bp}{9.02bp}\selectfont] (f7n29) at (151.850,55.920) {$4_{4}$};
  \node[inner sep=0pt,outer sep=0pt,font=\fontsize{7.52bp}{9.02bp}\selectfont] (f7n30) at (117.830,56.010) {$5_{5}$};
  \node[inner sep=0pt,outer sep=0pt,font=\fontsize{7.52bp}{9.02bp}\selectfont] (f7n31) at (134.930,72.885) {$3_{3}$};
  \node[inner sep=0pt,outer sep=0pt,font=\fontsize{7.52bp}{9.02bp}\selectfont] (f7n32) at (152.030,89.850) {$2_{2}$};
  \node[inner sep=0pt,outer sep=0pt,font=\fontsize{7.52bp}{9.02bp}\selectfont] (f7n33) at (168.995,106.725) {$1_{1}$};
  \node[anchor=base west,inner sep=0pt,font=\fontsize{9}{11}\selectfont] at (29.770,125.220) {(a)};
  \node[anchor=base west,inner sep=0pt,font=\fontsize{9}{11}\selectfont] at (128.770,125.220) {(b)};
  \node[anchor=base west,inner sep=0pt,font=\fontsize{9}{11}\selectfont] at (220.690,125.220) {(c)};
  \node[anchor=base west,inner sep=0pt,font=\fontsize{9}{11}\selectfont] at (320.290,125.220) {(d)};
\end{tikzpicture}%
}

\newcommand{\RushShiFigureEight}[1][]{%
\begin{tikzpicture}[x=1bp,y=-1bp,line cap=round,line join=round,#1]
  \draw[line width=0.200bp] (13.990,169.970) -- (21.990,169.970);
  \draw[line width=0.200bp] (37.990,169.970) -- (45.990,169.970);
  \draw[line width=0.200bp] (61.991,169.970) -- (69.991,169.970);
  \draw[line width=0.200bp] (85.990,169.970) -- (93.990,169.970);
  \draw[line width=0.200bp] (53.989,161.970) -- (53.989,153.970);
  \draw[line width=0.200bp] (152.718,10.594) -- (158.462,16.162);
  \draw[line width=0.200bp] (169.950,27.300) -- (175.694,32.868);
  \draw[line width=0.200bp] (187.183,44.005) -- (192.927,49.573);
  \draw[line width=0.200bp] (204.414,60.709) -- (210.158,66.277);
  \draw[line width=0.200bp] (175.870,44.180) -- (170.302,49.923);
  \draw[line width=0.200bp] (170.477,61.236) -- (176.221,66.805);
  \draw[line width=0.200bp] (187.534,66.629) -- (193.102,60.885);
  \draw[line width=0.200bp] (204.766,83.334) -- (210.334,77.590);
  \draw[line width=0.200bp] (187.709,77.941) -- (193.453,83.510);
  \draw[line width=0.200bp] (176.397,78.117) -- (170.829,83.860);
  \draw[line width=0.200bp] (193.630,94.823) -- (188.061,100.566);
  \draw[line width=0.200bp] (171.004,95.174) -- (176.748,100.743);
  \draw[line width=0.200bp] (188.237,111.878) -- (193.981,117.447);
  \draw[line width=0.200bp] (194.157,128.759) -- (188.589,134.503);
  \draw[line width=0.200bp] (153.948,89.781) -- (153.948,89.781);
  \draw[line width=0.200bp] (159.692,95.349) -- (154.124,101.093);
  \draw[line width=0.200bp] (176.925,112.054) -- (171.356,117.798);
  \draw[line width=0.200bp] (154.300,112.406) -- (160.043,117.974);
  \draw[line width=0.200bp] (171.532,129.111) -- (177.276,134.680);
  \draw[line width=0.200bp] (188.764,145.816) -- (194.508,151.384);
  \draw[line width=0.200bp] (205.996,162.521) -- (211.740,168.089);
  \draw[line width=0.200bp] (327.713,11.425) -- (322.100,17.125);
  \draw[line width=0.200bp] (310.873,28.525) -- (305.260,34.225);
  \draw[line width=0.200bp] (305.891,43.683) -- (311.532,49.355);
  \draw[line width=0.200bp] (294.577,43.651) -- (288.905,49.293);
  \draw[line width=0.200bp] (311.501,60.669) -- (305.829,66.310);
  \draw[line width=0.200bp] (288.873,60.607) -- (294.514,66.279);
  \draw[line width=0.200bp] (277.561,60.577) -- (271.889,66.218);
  \draw[line width=0.200bp] (294.484,77.593) -- (288.812,83.234);
  \draw[line width=0.200bp] (271.857,77.532) -- (277.498,83.204);
  \draw[line width=0.200bp] (305.798,77.624) -- (311.439,83.296);
  \draw[line width=0.200bp] (322.722,94.640) -- (328.364,100.312);
  \draw[line width=0.200bp] (311.409,94.609) -- (305.738,100.251);
  \draw[line width=0.200bp] (328.334,111.626) -- (322.662,117.267);
  \draw[line width=0.200bp] (288.782,94.548) -- (294.423,100.220);
  \draw[line width=0.200bp] (305.706,111.565) -- (311.347,117.236);
  \draw[line width=0.200bp] (294.393,111.534) -- (288.721,117.175);
  \draw[line width=0.200bp] (311.318,128.551) -- (305.646,134.193);
  \draw[line width=0.200bp] (288.690,128.490) -- (294.331,134.162);
  \draw[line width=0.200bp] (294.039,145.662) -- (288.297,151.233);
  \draw[line width=0.200bp] (276.815,162.375) -- (271.074,167.946);
  \node[inner sep=0pt,outer sep=0pt,font=\fontsize{7.41bp}{8.89bp}\selectfont] (f8n1) at (4.305,169.325) {$1$};
  \node[inner sep=0pt,outer sep=0pt,font=\fontsize{7.69bp}{9.22bp}\selectfont] (f8n2) at (28.110,169.415) {$2$};
  \node[inner sep=0pt,outer sep=0pt,font=\fontsize{7.55bp}{9.06bp}\selectfont] (f8n3) at (52.185,169.280) {$3$};
  \node[inner sep=0pt,outer sep=0pt,font=\fontsize{7.69bp}{9.22bp}\selectfont] (f8n4) at (76.395,169.415) {$4$};
  \node[inner sep=0pt,outer sep=0pt,font=\fontsize{7.69bp}{9.22bp}\selectfont] (f8n5) at (100.425,169.415) {$5$};
  \node[inner sep=0pt,outer sep=0pt,font=\fontsize{7.41bp}{8.89bp}\selectfont] (f8n6) at (52.455,145.295) {$6$};
  \node[inner sep=0pt,outer sep=0pt,font=\fontsize{7.52bp}{9.02bp}\selectfont] (f8n7) at (147.185,5.160) {$16_{1}$};
  \node[inner sep=0pt,outer sep=0pt,font=\fontsize{7.52bp}{9.02bp}\selectfont] (f8n8) at (164.510,21.855) {$15_{2}$};
  \node[inner sep=0pt,outer sep=0pt,font=\fontsize{7.52bp}{9.02bp}\selectfont] (f8n9) at (181.790,38.550) {$14_{3}$};
  \node[inner sep=0pt,outer sep=0pt,font=\fontsize{7.52bp}{9.02bp}\selectfont] (f8n10) at (198.980,55.245) {$13_{4}$};
  \node[inner sep=0pt,outer sep=0pt,font=\fontsize{7.52bp}{9.02bp}\selectfont] (f8n11) at (216.170,71.985) {$12_{5}$};
  \node[inner sep=0pt,outer sep=0pt,font=\fontsize{7.52bp}{9.02bp}\selectfont] (f8n12) at (165.050,55.830) {$11_{6}$};
  \node[inner sep=0pt,outer sep=0pt,font=\fontsize{7.52bp}{9.02bp}\selectfont] (f8n13) at (182.285,72.525) {$10_{3}$};
  \node[inner sep=0pt,outer sep=0pt,font=\fontsize{7.52bp}{9.02bp}\selectfont] (f8n14) at (199.520,89.175) {$9_{4}$};
  \node[inner sep=0pt,outer sep=0pt,font=\fontsize{7.52bp}{9.02bp}\selectfont] (f8n15) at (165.590,89.715) {$8_{2}$};
  \node[inner sep=0pt,outer sep=0pt,font=\fontsize{7.52bp}{9.02bp}\selectfont] (f8n16) at (182.825,106.500) {$7_{3}$};
  \node[inner sep=0pt,outer sep=0pt,font=\fontsize{7.52bp}{9.02bp}\selectfont] (f8n17) at (200.015,123.150) {$6_{6}$};
  \node[inner sep=0pt,outer sep=0pt,font=\fontsize{7.52bp}{9.02bp}\selectfont] (f8n18) at (148.760,106.950) {$5_{1}$};
  \node[inner sep=0pt,outer sep=0pt,font=\fontsize{7.52bp}{9.02bp}\selectfont] (f8n19) at (166.085,123.645) {$4_{2}$};
  \node[inner sep=0pt,outer sep=0pt,font=\fontsize{7.52bp}{9.02bp}\selectfont] (f8n20) at (183.365,140.430) {$3_{3}$};
  \node[inner sep=0pt,outer sep=0pt,font=\fontsize{7.52bp}{9.02bp}\selectfont] (f8n21) at (200.555,157.035) {$2_{4}$};
  \node[inner sep=0pt,outer sep=0pt,font=\fontsize{7.52bp}{9.02bp}\selectfont] (f8n22) at (217.790,173.775) {$1_{5}$};
  \node[inner sep=0pt,outer sep=0pt,font=\fontsize{7.52bp}{9.02bp}\selectfont] (f8n23) at (333.660,5.495) {$16_{5}$};
  \node[inner sep=0pt,outer sep=0pt,font=\fontsize{7.52bp}{9.02bp}\selectfont] (f8n24) at (316.830,22.595) {$15_{4}$};
  \node[inner sep=0pt,outer sep=0pt,font=\fontsize{7.52bp}{9.02bp}\selectfont] (f8n25) at (300.270,38.390) {$14_{3}$};
  \node[inner sep=0pt,outer sep=0pt,font=\fontsize{7.52bp}{9.02bp}\selectfont] (f8n26) at (317.190,55.400) {$11_{6}$};
  \node[inner sep=0pt,outer sep=0pt,font=\fontsize{7.52bp}{9.02bp}\selectfont] (f8n27) at (283.215,55.265) {$13_{2}$};
  \node[inner sep=0pt,outer sep=0pt,font=\fontsize{7.52bp}{9.02bp}\selectfont] (f8n28) at (300.180,72.320) {$10_{3}$};
  \node[inner sep=0pt,outer sep=0pt,font=\fontsize{7.52bp}{9.02bp}\selectfont] (f8n29) at (317.055,89.285) {$8_{4}$};
  \node[inner sep=0pt,outer sep=0pt,font=\fontsize{7.52bp}{9.02bp}\selectfont] (f8n30) at (334.020,106.295) {$5_{5}$};
  \node[inner sep=0pt,outer sep=0pt,font=\fontsize{7.52bp}{9.02bp}\selectfont] (f8n31) at (266.115,72.230) {$12_{1}$};
  \node[inner sep=0pt,outer sep=0pt,font=\fontsize{7.52bp}{9.02bp}\selectfont] (f8n32) at (283.125,89.195) {$9_{2}$};
  \node[inner sep=0pt,outer sep=0pt,font=\fontsize{7.52bp}{9.02bp}\selectfont] (f8n33) at (300.090,106.250) {$7_{3}$};
  \node[inner sep=0pt,outer sep=0pt,font=\fontsize{7.52bp}{9.02bp}\selectfont] (f8n34) at (316.965,123.215) {$4_{4}$};
  \node[inner sep=0pt,outer sep=0pt,font=\fontsize{7.52bp}{9.02bp}\selectfont] (f8n35) at (283.035,123.170) {$6_{6}$};
  \node[inner sep=0pt,outer sep=0pt,font=\fontsize{7.52bp}{9.02bp}\selectfont] (f8n36) at (300.000,140.180) {$3_{3}$};
  \node[inner sep=0pt,outer sep=0pt,font=\fontsize{7.52bp}{9.02bp}\selectfont] (f8n37) at (282.945,156.875) {$2_{2}$};
  \node[inner sep=0pt,outer sep=0pt,font=\fontsize{7.52bp}{9.02bp}\selectfont] (f8n38) at (265.620,173.660) {$1_{1}$};
  \node[anchor=base west,inner sep=0pt,font=\fontsize{9}{11}\selectfont] at (49.310,189.930) {(a)};
  \node[anchor=base west,inner sep=0pt,font=\fontsize{9}{11}\selectfont] at (176.630,189.930) {(b)};
  \node[anchor=base west,inner sep=0pt,font=\fontsize{9}{11}\selectfont] at (292.670,189.930) {(c)};
\end{tikzpicture}%
}

\newcommand{\RushShiFigureNine}[1][]{%
\begin{tikzpicture}[x=1bp,y=-1bp,line cap=round,line join=round,#1]
  \draw[line width=0.240bp] (14.352,331.008) -- (23.952,331.008);
  \draw[line width=0.240bp] (43.152,331.008) -- (52.752,331.008);
  \draw[line width=0.240bp] (71.953,331.008) -- (81.553,331.008);
  \draw[line width=0.240bp] (100.752,331.008) -- (110.352,331.008);
  \draw[line width=0.240bp] (62.351,321.408) -- (62.351,311.808);
  \draw[line width=0.240bp] (129.552,331.008) -- (139.152,331.008);
  \draw[line width=0.240bp] (305.410,324.387) -- (298.544,317.678);
  \draw[line width=0.240bp] (284.812,304.257) -- (277.947,297.547);
  \draw[line width=0.240bp] (264.216,284.128) -- (257.350,277.418);
  \draw[line width=0.240bp] (243.619,263.999) -- (236.753,257.289);
  \draw[line width=0.240bp] (223.021,243.869) -- (216.156,237.159);
  \draw[line width=0.240bp] (257.194,263.843) -- (263.905,256.977);
  \draw[line width=0.240bp] (236.597,243.714) -- (243.307,236.848);
  \draw[line width=0.240bp] (215.999,223.585) -- (222.709,216.719);
  \draw[line width=0.240bp] (263.748,243.401) -- (256.882,236.692);
  \draw[line width=0.240bp] (243.151,223.271) -- (236.286,216.562);
  \draw[line width=0.240bp] (256.726,223.116) -- (263.436,216.250);
  \draw[line width=0.240bp] (276.856,202.518) -- (283.566,195.653);
  \draw[line width=0.240bp] (296.985,181.921) -- (303.695,175.056);
  \draw[line width=0.240bp] (236.129,202.987) -- (242.839,196.121);
  \draw[line width=0.240bp] (263.280,202.675) -- (256.415,195.965);
  \draw[line width=0.240bp] (283.409,182.078) -- (276.544,175.368);
  \draw[line width=0.240bp] (256.259,182.389) -- (262.969,175.524);
  \draw[line width=0.240bp] (276.388,161.792) -- (283.098,154.927);
  \draw[line width=0.240bp] (242.683,182.546) -- (235.818,175.836);
  \draw[line width=0.240bp] (235.662,162.260) -- (242.371,155.394);
  \draw[line width=0.240bp] (262.813,161.949) -- (255.947,155.239);
  \draw[line width=0.240bp] (255.791,141.663) -- (262.501,134.798);
  \draw[line width=0.240bp] (303.539,161.480) -- (296.673,154.771);
  \draw[line width=0.240bp] (282.942,141.351) -- (276.076,134.641);
  \draw[line width=0.240bp] (262.344,121.221) -- (255.478,114.511);
  \draw[line width=0.240bp] (241.747,101.092) -- (234.882,94.382);
  \draw[line width=0.240bp] (242.215,141.819) -- (235.350,135.109);
  \draw[line width=0.240bp] (241.903,114.668) -- (235.193,121.533);
  \draw[line width=0.240bp] (221.618,121.689) -- (214.753,114.979);
  \draw[line width=0.240bp] (221.306,94.538) -- (214.596,101.404);
  \draw[line width=0.240bp] (255.323,100.937) -- (262.033,94.071);
  \draw[line width=0.240bp] (261.876,80.494) -- (255.011,73.785);
  \draw[line width=0.240bp] (241.436,73.941) -- (234.726,80.806);
  \draw[line width=0.240bp] (254.855,60.209) -- (261.565,53.343);
  \draw[line width=0.240bp] (274.984,39.612) -- (281.694,32.746);
  \draw[line width=0.240bp] (295.114,19.015) -- (301.825,12.150);
  \node[inner sep=0pt,outer sep=0pt,font=\fontsize{8.89bp}{10.67bp}\selectfont] (f9n1) at (4.566,329.802) {$1$};
  \node[inner sep=0pt,outer sep=0pt,font=\fontsize{9.22bp}{11.07bp}\selectfont] (f9n2) at (33.132,329.910) {$2$};
  \node[inner sep=0pt,outer sep=0pt,font=\fontsize{9.06bp}{10.87bp}\selectfont] (f9n3) at (62.022,329.748) {$3$};
  \node[inner sep=0pt,outer sep=0pt,font=\fontsize{9.22bp}{11.07bp}\selectfont] (f9n4) at (91.074,329.910) {$4$};
  \node[inner sep=0pt,outer sep=0pt,font=\fontsize{9.22bp}{11.07bp}\selectfont] (f9n5) at (119.910,329.910) {$5$};
  \node[inner sep=0pt,outer sep=0pt,font=\fontsize{9.39bp}{11.27bp}\selectfont] (f9n6) at (148.908,329.856) {$6$};
  \node[inner sep=0pt,outer sep=0pt,font=\fontsize{8.89bp}{10.67bp}\selectfont] (f9n7) at (62.346,300.966) {$7$};
  \node[inner sep=0pt,outer sep=0pt,font=\fontsize{9.02bp}{10.83bp}\selectfont] (f9n8) at (313.320,331.428) {$1_{6}$};
  \node[inner sep=0pt,outer sep=0pt,font=\fontsize{9.02bp}{10.83bp}\selectfont] (f9n9) at (292.692,311.232) {$2_{5}$};
  \node[inner sep=0pt,outer sep=0pt,font=\fontsize{9.02bp}{10.83bp}\selectfont] (f9n10) at (272.064,291.144) {$3_{4}$};
  \node[inner sep=0pt,outer sep=0pt,font=\fontsize{9.02bp}{10.83bp}\selectfont] (f9n11) at (251.490,271.056) {$4_{3}$};
  \node[inner sep=0pt,outer sep=0pt,font=\fontsize{9.02bp}{10.83bp}\selectfont] (f9n12) at (230.862,250.860) {$6_{2}$};
  \node[inner sep=0pt,outer sep=0pt,font=\fontsize{9.02bp}{10.83bp}\selectfont] (f9n13) at (210.180,230.826) {$11_{1}$};
  \node[inner sep=0pt,outer sep=0pt,font=\fontsize{9.02bp}{10.83bp}\selectfont] (f9n14) at (271.578,250.482) {$5_{7}$};
  \node[inner sep=0pt,outer sep=0pt,font=\fontsize{9.02bp}{10.83bp}\selectfont] (f9n15) at (251.058,230.286) {$7_{3}$};
  \node[inner sep=0pt,outer sep=0pt,font=\fontsize{9.02bp}{10.83bp}\selectfont] (f9n16) at (230.376,210.144) {$12_{2}$};
  \node[inner sep=0pt,outer sep=0pt,font=\fontsize{9.02bp}{10.83bp}\selectfont] (f9n17) at (271.092,209.712) {$8_{4}$};
  \node[inner sep=0pt,outer sep=0pt,font=\fontsize{9.02bp}{10.83bp}\selectfont] (f9n18) at (250.572,189.570) {$13_{3}$};
  \node[inner sep=0pt,outer sep=0pt,font=\fontsize{9.02bp}{10.83bp}\selectfont] (f9n19) at (229.944,169.482) {$16_{7}$};
  \node[inner sep=0pt,outer sep=0pt,font=\fontsize{9.02bp}{10.83bp}\selectfont] (f9n20) at (291.288,189.084) {$9_{5}$};
  \node[inner sep=0pt,outer sep=0pt,font=\fontsize{9.02bp}{10.83bp}\selectfont] (f9n21) at (270.660,168.996) {$14_{4}$};
  \node[inner sep=0pt,outer sep=0pt,font=\fontsize{9.02bp}{10.83bp}\selectfont] (f9n22) at (250.086,148.854) {$17_{3}$};
  \node[inner sep=0pt,outer sep=0pt,font=\fontsize{9.02bp}{10.83bp}\selectfont] (f9n23) at (229.458,128.712) {$19_{2}$};
  \node[inner sep=0pt,outer sep=0pt,font=\fontsize{9.02bp}{10.83bp}\selectfont] (f9n24) at (208.776,108.570) {$22_{1}$};
  \node[inner sep=0pt,outer sep=0pt,font=\fontsize{9.02bp}{10.83bp}\selectfont] (f9n25) at (311.484,168.456) {$10_{6}$};
  \node[inner sep=0pt,outer sep=0pt,font=\fontsize{9.02bp}{10.83bp}\selectfont] (f9n26) at (290.748,148.368) {$15_{5}$};
  \node[inner sep=0pt,outer sep=0pt,font=\fontsize{9.02bp}{10.83bp}\selectfont] (f9n27) at (270.174,128.226) {$18_{4}$};
  \node[inner sep=0pt,outer sep=0pt,font=\fontsize{9.02bp}{10.83bp}\selectfont] (f9n28) at (249.654,108.138) {$20_{3}$};
  \node[inner sep=0pt,outer sep=0pt,font=\fontsize{9.02bp}{10.83bp}\selectfont] (f9n29) at (228.972,87.996) {$23_{2}$};
  \node[inner sep=0pt,outer sep=0pt,font=\fontsize{9.02bp}{10.83bp}\selectfont] (f9n30) at (269.688,87.510) {$21_{7}$};
  \node[inner sep=0pt,outer sep=0pt,font=\fontsize{9.02bp}{10.83bp}\selectfont] (f9n31) at (249.168,67.422) {$24_{3}$};
  \node[inner sep=0pt,outer sep=0pt,font=\fontsize{9.02bp}{10.83bp}\selectfont] (f9n32) at (269.256,46.740) {$25_{4}$};
  \node[inner sep=0pt,outer sep=0pt,font=\fontsize{9.02bp}{10.83bp}\selectfont] (f9n33) at (289.344,26.220) {$26_{5}$};
  \node[inner sep=0pt,outer sep=0pt,font=\fontsize{9.02bp}{10.83bp}\selectfont] (f9n34) at (309.648,5.592) {$27_{6}$};
  \node[anchor=base west,inner sep=0pt,font=\fontsize{9}{11}\selectfont] at (73.272,348.768) {(a)};
  \node[anchor=base west,inner sep=0pt,font=\fontsize{9}{11}\selectfont] at (256.992,348.768) {(b)};
\end{tikzpicture}%
}

\begin{document}
\title[Decoration functions for affine geometric crystals]
{Decoration functions for affine geometric crystals associated to cominuscule representations
}

\author{MASATO OKADO}

\address{Osaka Central Advanced Mathematical Institute \&
Department of Mathematics, Osaka Metropolitan University,
3-3-138 Sugimoto, Sumiyoshi-ku, Osaka, 558-8585, Japan}
\email{okado@omu.ac.jp}

\thanks{M.Okado is supported by JSPS KAKENHI Grant Number~JP19K03426. This work was partly supported by Osaka Central Advanced Mathematical Institute (MEXT Joint Usage/Research Center on Mathematics and Theoretical Physics JPMXP0619217849).}

\begin{abstract}
Decoration functions are found for affine geometric crystals associated to cominuscule representations.
A certain poset, called heap, constructed from the associated Weyl group element plays an essential
role. Applying the ultra-discretization functor, we obtain a polytopal realization of the corresponding 
Kirillov-Reshetikhin crystal for an arbitrary level.
\end{abstract}

\maketitle
\setcounter{tocdepth}{1}

\section{Introduction}

Geometric crystals were introduced by Berenstein and Kazhdan as an algebro-geometric analogue of 
Kashiwara crystals \cite{BK}. A geometric crystal consists of a variety $X$, a rational 
$\bbC^\times$-action $e_i:\bbC^\times\times X\longrightarrow X$ and rational functions 
$\gamma_i,\veps_i:X\longrightarrow\bbC$ for each $i$ corresponding to a simple root $\alpha_i$
which satisfy certain conditions (see \S\ref{subsec:schubert}). This structure is not
merely similar to the one of crystals, but there is a more direct relation,
that is, ultra-discretization functor $\UD$. This is a functor from the category of positive
geometric crystals to that of crystals. Applying this functor, positive
rational functions are transferred to piecewise linear functions.

In \cite{KNO}, for each nonexceptional affine Lie algebra $\geh$, a positive geometric crystal
was constructed. The application of $\UD$ yielded the limit of a coherent family of perfect crystals
for the Langlands dual Lie algebra $\geh^L$. This crystal is a free crystal, namely, it is a lattice $\bbZ^l$
as a set and the Kashiwara operator $\tilde e_i$ acts as a bijection. Therefore, in order to obtain a crystal
for a finite-dimensional $U_q(\geh^L)$-module, one needs to extract a suitable subset from
the lattice. The recipe to do this is already given in \cite{BK}. For the reductive algebraic group
case, they constructed the so called decoration function and by applying $\UD$ to it, they obtained 
a direct sum of crystals of finite-dimensional irreducible modules of a quantum group.
In affine type $A$, Frieden obtained the decoration function in \cite{F}. By ultra-discretizing
this function, he obtained the Gelfand-Tsetlin polytope corresponding to a finite-dimensional
$\mathfrak{gl}_n$-module of rectangular shape.

In this paper, we extend Frieden's result to all cases when our $\geh$-module restricts to 
cominuscule representations. The exceptional cases $\geh=E_6^{(1)},E_7^{(1)}$ are also included.
We note that in the crystal side, they correspond to minuscule representations. 
For the list of cases we consider, see Table \ref{tab:cases}.
To construct the affine geometric crystal structure, we follow \cite{KNO}. Except case (C) and (Dn) listed
in Table \ref{tab:cases}, we can check that our geometric crystals also have the positive structure.
See \cite{IMP,MP1,MP2} for partial results. We next define
the decoration function. To define it, we use a certain poset, called heap, constructed from 
the Weyl group element. From certain distinguished properties of this Weyl group element, we can
show the function constructed by looking at the heap satisfies the required property as a decoration
function.

By applying $\UD$ for positive geometric crystals, we obtain a crystal, known as a 
Kirillov-Reshetikhin crystal. It is the crystal
basis of a finite-dimensional $U_q(\geh^L)$-module. It contains the positive integer parameter $s$
that agrees with the level as a perfect crystal. There is a dilation parameter $t$ in the geometric 
crystal side and it ultra-discretizes to the level $s$, thereby obtaining a new realization of the
Kirillov-Reshetikhin crystal as a polytope, where $s$ appears as a dilation parameter.

From the analysis of the characters of Kirillov-Reshetikhin modules, Chul-hee Lee conjectured
that for each Dynkin node $r$ for a finite-dimensional simple Lie algebra, there exists a rational
convex polytope $\mathcal{P}^{(r)}$ such that the set of lattice points of the $s$-th dilate 
$s\mathcal{P}^{(r)}$ has an affine crystal structure isomorphic to the KR crystal $B^{r,s}$ 
\cite[Conjecture 5.20]{L}. We have settled it when the corresponding KR module for $s=1$ is 
minuscule.

\section*{Acknowledgements}
The author received a great deal of help from many people in the process of completing this paper.
He thanks Takuma Seno for teaching him the Ehrhart theory in his seminars. He thanks Akihiro Higashitani 
and Mikiya Masuda for giving me an opportunity to talk at Osaka Combinatorics Seminar on August 7, 
2026, where the author learned many things from the audience. 
He thanks Takeshi Ikeda, Yuki Kanakubo, Hayato Koike, Satoshi Naito, Toshiki Nakashima and Soichi 
Okada for the discussions and comments at this seminar or on other occasions. 
He also thanks Jae-Hoon Kwon for inviting me to Seoul National University to give a series of
talks on this topic during September 14-18, 2026. Last but not least, he thanks Chul-hee Lee for
letting me know his paper \cite{L} and helping me finish huge calculations by ChatGPT for type $E_7^{(1)}$ 
that Mathematica could not finish.

\section{Kirillov-Reshetikhin modules}

\subsection{Notations on affine Lie algebras}

Let $\geh$ be an affine Lie algebra with a generalized Cartan matrix
$A=(a_{ij})_{i,j\in I}$, where $I$ is the index set of the nodes of the Dynkin diagram.
We fix $I$ as in \cite{Kac} and set $I_0=I\setminus\{0\}$.
We denote by $\geh_0$ the finite-dimensional simple Lie algebra whose Dynkin diagram is obtained from 
the one for $\geh$ by removing the node $0$.
Denote by $\mathfrak{h}$ the Cartan subalgebra and let $\{\alpha_i\}_{i\in I}\subset\mathfrak{h}^*$ and 
$\{\alpha^\vee_i\}_{i\in I}\subset\mathfrak{h}$ be the sets of simple roots and coroots. 
They satisfy $\pair{\alpha_i^\vee,\alpha_j}=a_{ij}$.
Let $P$ be the weight lattice, $\{\Lambda_i\}_{\in I}$ the fundamental weights and 
$c$ the canonical central element of $\geh$.
We set $\varpi_i=\Lambda_i-\pair{c,\Lambda_i}\Lambda_0$ for $i\in I_0$ and call them 
level 0 fundamental weights. $\{\varpi_i\}_{i\in I_0}$ is identified with the set of fundamental weights
of $\geh_0$.
Let $W$ be the  Weyl group of $\geh$ and let $s_i$ ($i\in I$) be a simple reflection of $W$.
It acts on $P$ by $s_i(\la)=\la-\pair{\alpha^\vee_i,\la}\alpha_i$. 

\subsection{Irreducible Kirillov-Reshetikhin modules} \label{subsec:irr-KR}

Let $U'_q(\geh)$ be the quantum affine algebra associated to $\geh$ without the degree operator
$q^d$. There exists a family of finite-dimensional $U'_q(\geh)$-modules called Kirillov-Reshetikhin 
modules, KR modules for short. They have many good properties, such as the existence of Kashiwara
crystal basis. They are parametrized by a pair $(r,s)$ where $r\in I_0$ and $s$ is a positive integer.
Let us denote it by $W^{r,s}$.
KR modules are irreducible as $U'_q(\geh)$-modules, but usually are not irreducible as 
$U_q(\geh_0)$-modules. However, there are some cases that are still irreducible as 
$U_q(\geh_0)$-modules. In Table 1, we represent a Dynkin node $r$ as filled circle if $W^{r,s}$
is irreducible as a $U_q(\geh_0)$-module for any $s$. There are also such pairs $(\geh,r)=
(A^{(2)}_{2n-1},r=1),(D^{(2)}_{n+1},r=n)$ when $\geh$ is twisted, but we do not treat these cases in this
paper.

\begin{table}[h] 
\begin{tabular}[t]{rl} \label{tab:Dynkin}
\begin{minipage}[b]{4em}
\begin{flushright}
$A_n^{(1)}$:\\$(n \ge 2)$
\end{flushright}
\end{minipage}&
\begin{picture}(106,40)(-5,-5)
\multiput( 0,0)(20,0){2}{\circle*{6}}
\multiput(80,0)(20,0){2}{\circle*{6}}
\put(50,20){\circle{6}}
\multiput( 3,0)(20,0){2}{\line(1,0){14}}
\multiput(63,0)(20,0){2}{\line(1,0){14}}
\multiput(39,0)(4,0){6}{\line(1,0){2}}
\put(2.78543,1.1142){\line(5,2){44.429}}
\put(52.78543,18.8858){\line(5,-2){44.429}}
\put(0,-5){\makebox(0,0)[t]{$1$}}
\put(20,-5){\makebox(0,0)[t]{$2$}}
\put(80,-5){\makebox(0,0)[t]{$n\!\! -\!\! 1$}}
\put(100,-5){\makebox(0,0)[t]{$n$}}
\put(55,20){\makebox(0,0)[lb]{$0$}}
\end{picture}
\\
&
\\
\begin{minipage}[b]{4em}
\begin{flushright}
$B_n^{(1)}$:\\$(n \ge 3)$
\end{flushright}
\end{minipage}&
\begin{picture}(126,40)(-5,-5)
\put( 0,0){\circle*{6}}
\multiput(20,0)(20,0){2}{\circle{6}}
\multiput(100,0)(20,0){2}{\circle{6}}
\put(20,20){\circle{6}}
\multiput( 3,0)(20,0){3}{\line(1,0){14}}
\multiput(83,0)(20,0){1}{\line(1,0){14}}
\put(20,3){\line(0,1){14}}
\multiput(102.85,-1)(0,2){2}{\line(1,0){14.3}} 
\multiput(59,0)(4,0){6}{\line(1,0){2}} 
\put(110,0){\makebox(0,0){$>$}}
\put(0,-5){\makebox(0,0)[t]{$1$}}
\put(20,-5){\makebox(0,0)[t]{$2$}}
\put(40,-5){\makebox(0,0)[t]{$3$}}
\put(100,-5){\makebox(0,0)[t]{$n\!\! -\!\! 1$}}
\put(120,-5){\makebox(0,0)[t]{$n$}}
\put(25,20){\makebox(0,0)[l]{$0$}}

\end{picture}
\\
&
\\
\begin{minipage}[b]{4em}
\begin{flushright}
$C_n^{(1)}$:\\$(n \ge 2)$
\end{flushright}
\end{minipage}&
\begin{picture}(126,20)(-5,-5)
\multiput( 0,0)(20,0){3}{\circle{6}}
\put(100,0){\circle{6}}
\put(120,0){\circle*{6}}
\multiput(23,0)(20,0){2}{\line(1,0){14}}
\put(83,0){\line(1,0){14}}
\multiput( 2.85,-1)(0,2){2}{\line(1,0){14.3}} 
\multiput(102.85,-1)(0,2){2}{\line(1,0){14.3}} 
\multiput(59,0)(4,0){6}{\line(1,0){2}} 
\put(10,0){\makebox(0,0){$>$}}
\put(110,0){\makebox(0,0){$<$}}
\put(0,-5){\makebox(0,0)[t]{$0$}}
\put(20,-5){\makebox(0,0)[t]{$1$}}
\put(40,-5){\makebox(0,0)[t]{$2$}}
\put(100,-5){\makebox(0,0)[t]{$n\!\! -\!\! 1$}}
\put(120,-5){\makebox(0,0)[t]{$n$}}

\end{picture}
\\
&
\\
\begin{minipage}[b]{4em}
\begin{flushright}
$D_n^{(1)}$:\\$(n \ge 4)$
\end{flushright}
\end{minipage}&
\begin{picture}(106,40)(-5,-5)
\put( 0,0){\circle*{6}}
\put(20,0){\circle{6}}
\put(80,0){\circle{6}}
\put(100,0){\circle*{6}}
\put(20,20){\circle{6}}
\put(80,20){\circle*{6}}
\multiput( 3,0)(20,0){2}{\line(1,0){14}}
\multiput(63,0)(20,0){2}{\line(1,0){14}}
\multiput(39,0)(4,0){6}{\line(1,0){2}}
\multiput(20,3)(60,0){2}{\line(0,1){14}}
\put(0,-5){\makebox(0,0)[t]{$1$}}
\put(20,-5){\makebox(0,0)[t]{$2$}}
\put(80,-5){\makebox(0,0)[t]{$n\!\! - \!\! 2$}}
\put(103,-5){\makebox(0,0)[t]{$n\!\! -\!\! 1$}}
\put(25,20){\makebox(0,0)[l]{$0$}}
\put(85,20){\makebox(0,0)[l]{$n$}}
\end{picture}
\\
&
\\

\end{tabular}
\begin{tabular}[t]{rl}
$E_6^{(1)}$:&
\begin{picture}(86,60)(-5,-5)
\put(0,0){\circle*{6}}
\multiput(20,0)(20,0){3}{\circle{6}}
\put(80,0){\circle*{6}}
\multiput(40,20)(0,20){2}{\circle{6}}
\multiput(3,0)(20,0){4}{\line(1,0){14}}
\multiput(40, 3)(0,20){2}{\line(0,1){14}}
\put( 0,-5){\makebox(0,0)[t]{$1$}}
\put(20,-5){\makebox(0,0)[t]{$2$}}
\put(40,-5){\makebox(0,0)[t]{$3$}}
\put(60,-5){\makebox(0,0)[t]{$4$}}
\put(80,-5){\makebox(0,0)[t]{$5$}}
\put(45,20){\makebox(0,0)[l]{$6$}}
\put(45,40){\makebox(0,0)[l]{$0$}}
\end{picture}
\\
&
\\
$E_7^{(1)}$:&
\begin{picture}(126,40)(-5,-5)
\multiput(0,0)(20,0){6}{\circle{6}}
\put(120,0){\circle*{6}}
\put(60,20){\circle{6}}
\multiput(3,0)(20,0){6}{\line(1,0){14}}
\put(60, 3){\line(0,1){14}}
\put( 0,-5){\makebox(0,0)[t]{$0$}}
\put(20,-5){\makebox(0,0)[t]{$1$}}
\put(40,-5){\makebox(0,0)[t]{$2$}}
\put(60,-5){\makebox(0,0)[t]{$3$}}
\put(80,-5){\makebox(0,0)[t]{$4$}}
\put(100,-5){\makebox(0,0)[t]{$5$}}
\put(120,-5){\makebox(0,0)[t]{$6$}}
\put(65,20){\makebox(0,0)[l]{$7$}}
\end{picture}
\\
\end{tabular}
\caption{Dynkin diagrams that have irreducible KR modules. 
If a Dynkin node is filled, the corresponding KR modules are irreducible as $U_q(\geh_0)$-modules.}
\label{tab:Dynkin}
\end{table}

In view of the equivalence under a Dynkin diagram automorphism, we consider the following cases
from Table \ref{tab:Dynkin}.

\begin{table}[htbp]
\begin{tabular}{|l|l|l|l|} \hline
(A)&$A^{(1)}_n,1\le r\le n$&(E6)&$E^{(1)}_6,r=1$\\
(B)&$B^{(1)}_n,r=1$ &(E7)&$E^{(1)}_7,r=6$  \\
(C)&$C^{(1)}_n,r=n$ && \\
(D1)&$D^{(1)}_n,r=1$ && \\
(Dn)&$D^{(1)}_n,r=n$ && \\
\hline
\end{tabular}
\medskip
\caption{The cases we consider.} \label{tab:cases}
\vspace{-3mm}
\end{table}
\noindent
If we make another table for the triple $(\geh_0,\geh_0^L,\varpi_r)$ from $(\geh,r)$ in 
all cases in Table \ref{tab:cases}, we get Table \ref{tab:minuscule}. $\geh_0^L$ is the Langlands dual of
$\geh_0$. We also included highest 
weights that can be mapped by a Dynkin diagram automorphism in parentheses. The table
consisting of the middle ($\geh_0^L$) and right ($\varpi_r$) columns is exactly the one 
of so-called minuscule weights. Let $\ovl{W}$ be the Weyl group of $\geh_0^L$. 
If $\la$ is a dominant integral weight and the only weights occurring in the irreducible highest
weight representation of highest weight $\la$ are the weights in the $W$-orbit $W\la$, 
then $\la$ is called minuscule. Dually, $\varpi_r$ of $\geh_0$ is called cominuscule if
$\varpi_r$ of $\geh_0^L$ is minuscule. Note that the Weyl group of $\geh_0$ and that of $\geh_0^L$ are
the same.

\begin{table}[htbp]
\begin{tabular}{|l|l|l|} \hline
$\geh_0$  & $\geh_0^L$ & $\varpi_r$ \\ \hline
$A_n$ & $A_n$ & $\varpi_1,\dots,\varpi_n$ \\
$B_n$ & $C_n$ & $\varpi_1$ \\
$C_n$ & $B_n$ & $\varpi_n$ \\
$D_n$ & $D_n$ & $\varpi_1,\varpi_n\,(\varpi_{n-1})$ \\
$E_6$ & $E_6$ & $\varpi_1\,(\varpi_5)$ \\
$E_7$ & $E_7$ & $\varpi_6$ \\ \hline
\end{tabular}
\medskip
\caption{Cominuscule weights.} \label{tab:minuscule}
\vspace{-5mm}
\end{table}

\subsection{Corresponding KR crystals} \label{subsec:KRcrystal}
In \cite{HKOTY,HKOTT}, it was conjectured that every KR module has a crystal basis in the sense of
Kashiwara. The existence of crystal basis for the KR module $W^{r,s}$ in Table \ref{tab:Dynkin} 
was shown in \cite[Proposition 3.4.4]{KMN2}.

The KR crystal $B^{r,s}$ is intimately related to an element of the extended Weyl group $\widetilde{W}$
of $\geh$. For extended Weyl groups, see \cite[\S2.9.1]{Ka}. We have
\begin{equation} \label{extW}
\widetilde{W}=\mathrm{Aut}_0(\mathrm{Dyn})\ltimes W,
\end{equation}
where $\mathrm{Aut}_0(\mathrm{Dyn})$ is a certain subgroup of Dynkin diagram automorphisms.
In $\widetilde{W}$, there is an element $t(\xi_0)$ called translation which acts on $P$ as
\[
t(\xi_0)(\la):=\la+(\delta,\la)\xi-(\xi,\la)\delta-\frac{(\xi,\xi)}2(\delta,\la)\delta,
\]
where $\delta$ is the null root, $(\cdot,\cdot)$ is a $W$-invariant non-degenerate symmetric
bilinear form normalized by $(\delta,\la)=\langle c,\la\rangle$ for any $\la\in\mathfrak{h}^*$ and
$c$ is the canonical central element. $t(\xi_0)$ does not depend on the choice of $\xi$ such that
$cl(\xi)=\xi_0$ where $cl:P\rightarrow P/\bbZ\delta$. 
Set  $c_r^\vee=\max(1,\frac2{(\al_r,\al_r)})$.
Then $t(m\varpi_i)$ belongs to $\widetilde W$ if and only if $m\in c_i^\vee\bbZ$.
By \eqref{extW}, we can write $t(c_r^\vee\varpi_r)=\sigma w$, where $\sigma$ is a Dynkin 
diagram automorphism and $w\in W$. Let $B(\la)$ be the highest weight $U_q(\geh)$-crystal
of a dominant integral highest weight $\la$ of level $s$. 
Then we have an isomorphism $B(\sigma\la)\simeq B(\la)\ot B^{r,c_r^\vee s}$
as $U_q(\geh)$-crystals and the Demazure crystal $B_w(s\Lambda_r)$ is isomorphic
to $B^{r,c_r^\vee s}$ as $U_q(\geh_0)$-crystals. See \cite{KMN1,Ka,HKOTY,HKOTT} and references
therein.

In all cases we consider in Table \ref{tab:cases}, we have $c_r^\vee=1$. 
We list the explicit form of $\sigma$ and $w$ below.
\[
\sigma=
 \begin{cases}\al_i\rightarrow\al_{i+r\,(\text{mod}\,n+1)}&\text{for }(A),\\
\al_0\leftrightarrow \al_1&\text{for }(B), \\
\al_0\leftrightarrow \al_1\text{ and }
\al_{n-1}\leftrightarrow \al_{n}&\text{for }(D1),\\
\al_i\leftrightarrow\al_{n-i}&\text{for }(Dn)\text{ if $n$ is even},(C),\\
\al_0\rightarrow\al_n\rightarrow\al_1\rightarrow\al_{n-1}\rightarrow\al_0,
\al_i\leftrightarrow\al_{n-i}\,(2\le i\le n-2)&\text{for }(Dn)\text{ if $n$ is odd},\\
\al_0\rightarrow\al_1\rightarrow\al_5\rightarrow\al_0\text{ and }
\al_2\rightarrow\al_4\rightarrow\al_6\rightarrow\al_2&\text{for }(E6),\\
\al_0\leftrightarrow\al_6,\al_1\leftrightarrow\al_5\text{ and }\al_2\leftrightarrow\al_4&\text{for }(E7),\\

\end{cases}
\]
\[
w=
\begin{cases}
(s_{r'}s_{r'-1}\cd s_1)(s_{r'+1}s_{r'}\cd s_2)\cd(s_ns_{n-1}\cd s_r)&\text{for }(A),\\
(s_1s_2\cd s_n)(s_{n-1}\cd s_2s_1)
&\text{for }(B),\\
(s_ns_{n-1}\cd s_1)(s_ns_{n-1}\cd s_2)\cd (s_ns_{n-1})s_n
&\text{for }(C),\\
(s_1s_2\cd s_n)(s_{n-2}\cd s_2s_1)
&\text{for }(D1),\\
(s_ns_{n-2}\cd s_1)(s_{n-1}s_{n-2}\cd s_2)\cd (s_{n-1}s_{n-2})s_n
\quad&\text{for }(Dn)\text{ if $n$ is even},\\
(s_{n-1}s_{n-2}\cd s_1)(s_{n}s_{n-2}\cd s_2)\cd (s_{n-1}s_{n-2})s_n
\quad&\text{for }(Dn)\text{ if $n$ is odd},\\
s_5s_4s_3s_2s_1s_6s_3s_2s_4s_3s_6s_5s_4s_3s_2s_1
&\text{for }(E6),\\
s_6s_5s_4s_3s_7s_2s_3s_4s_5s_6s_1s_2s_3s_4s_5s_7s_3s_4s_2s_3s_7s_1s_2s_3s_4s_5s_6
&\text{for }(E7).\\
\end{cases}
\]
Here, in the descricption of $w$ in case (A), $r'=n+1-r$.

\subsection{Cominuscule heap}

The Weyl group elements $w$ which appeared in the previous subsection have a nice property,
called fully commutative in \cite{Stem}. Any reduced expression for $w$ can be obtained from any other 
by means of braid relations that only involve commuting generators.
This property enables us to define a poset $P_w$, called heap, as follows.
Let $s_{i_1}s_{i_2}\cd s_{i_l}$ be a reduced expression of $w$. $P_w$ is the poset 
$\{1,2,\ldots,l\}$ with a partial ordering on it via the transitive closure of the relations $p<q$ if $p<q$ in 
integers and $s_{i_p}$ and $s_{i_q}$ do not commute. We illustrate the heaps corresponding to $w$ in the
previous subsection in Appendix \ref{app:minuscule-heaps}.

\section{Geometric Crystals}

\subsection{Geometric crystal on Schubert cell}
\label{subsec:schubert}

Let $X$ be a variety, 
$\gamma_i,\veps_i\colon X\longrightarrow \mathbb{C}$ ($i\in I$) 
rational functions on $X$, and
{$e_i\colon\mathbb{C}^\times \times X\longrightarrow X$}
$((c,x)\mapsto e^c_i(x))$ a
rational $\mathbb{C}^\times$-action.
For $w\in W$, define 
\[
 R(w)= \set{{\bf i}=(i_1,i_2,\cd,i_l)\in I^l}{s_{i_1}s_{i_2}\cd s_{i_l}\text{ is a reduced expression of }w}.
\]
Set 
$\alpha^{(j)}= s_{i_l}\cd s_{i_{j+1}}(\alpha_{i_j})$ 
$(1\leq j\leq l)$ and 
\begin{eqnarray*}
e_{\bf i}\colon T\times X&\rightarrow &X\\
(t,x)&\mapsto &e_{\bf i}^t(x)\seteq e_{i_1}^{\alpha^{(1)}(t)}
e_{i_2}^{\alpha^{(2)}(t)}\cd e_{i_l}^{\alpha^{(l)}(t)}(x).
\label{tx}
\end{eqnarray*}
Let $G$ be the Kac-Moody group associated to $\geh$. 
A quadruple $(X,\{e_i\}_{i\in I},\{\gamma_i\}_{i\in I},
\{\veps_i\}_{i\in I})$ is called a $G$ (or $\geh$)-geometric crystal
if
\begin{enumerate}
\item
$\{1\}\times X\subset dom(e_i)$ 
for any $i\in I$,
\item
$\gamma_j(e^c_i(x))=c^{a_{ij}}\gamma_j(x)$,
\item
{$e_{\bf i}=e_{\bf i'}$}
for any 
$w\in W$ and ${\bf i}$, 
${\bf i'}\in R(w)$,
\item
$\veps_i(e_i^c(x))=c^{-1}\veps_i(x)$.
\end{enumerate}
The condition (3) is 
equivalent to the so-called Verma relations.

Let $X\seteq G/B$ be the flag 
variety, which is the inductive limit 
of finite-dimensional projective varieties.
For $w\in W$, let $X_w\seteq BwB/B\subset X$ be the
Schubert cell associated with $w$, which has 
a natural geometric crystal structure
(\cite{BK}, \cite{Na}).
For ${\bf i}=(i_1,\cd,i_l)\in R(w)$, set 
\begin{equation}
B_{\bf i}^-
\seteq \{Y_{i_1}(c_1)\cd Y_{i_l}(c_l)
\,\vert\, c_1,\ldots,c_l\in\mathbb{C}^\times\}\subset B^-
\label{bw1}
\end{equation}
where $Y_i(c)\seteq y_i(c^{-1})\alpha_i^\vee(c)$.
Then $B_{\bf i}^-$ 
is birationally isomorphic to $X_w$
and endowed with the induced geometric crystal structure.
The explicit form of the action $e^c_i$ on 
$B_{\bf i}^-$ is given by
\[
e_i^c(Y_{i_1}(c_1)\cd Y_{i_l}(c_l))
=Y_{i_1}(\mathcal{C}_1)\cd Y_{i_l}(\mathcal{C}_l)
\]
where
\begin{equation} \label{eici}
\mathcal{C}_j\seteq 
c_j\cdot \frac{\displaystyle \sum_{1\leq m\leq l,\,i_m=i}
 \frac{c^{\theta(m\le j)}}
{c_1^{a_{i_1,i}}\cd c_{m-1}^{a_{i_{m-1},i}}c_m}}
{\displaystyle\sum_{1\leq m\le l,\,i_m=i} 
 \frac{c^{\theta(m<j)}}
{c_1^{a_{i_1,i}}\cd c_{m-1}^{a_{i_{m-1},i}}c_m}}.
\end{equation} 
Here $\theta(c)=1$ if the condition $c$ is true, $=0$ otherwise.
We also have the explicit forms of the
rational functions $\veps_i$ and $\gamma_i$.
\begin{equation} \label{eps-gamma}
 \veps_i(Y_{i_1}(c_1)\cd Y_{i_l}(c_l))=
\hspace*{-3ex}\sum_{1\leq m\leq l,\,i_m=i} \frac{1}
{c_1^{a_{i_1,i}}\cd c_{m-1}^{a_{i_{m-1},i}}c_m},\quad
\gamma_i(Y_{i_1}(c_1)\cd Y_{i_l}(c_l))
=c_1^{a_{i_1,i}}\cd c_l^{a_{i_l,i}}.
\end{equation}
We also define the function $\varphi_i$ by $\veps_i\gamma_i$. We give its formula
below for later use.
\begin{equation} \label{phi}
 \vphi_i(Y_{i_1}(c_1)\cd Y_{i_l}(c_l))=
\hspace*{-3ex}\sum_{1\leq m\leq l,\,i_m=i}c_m c_{m+1}^{a_{i_{m+1},i}}\cd c_l^{a_{i_l,i}}.
\end{equation}

\subsection{Geometric crystal associated with irreducible KR modules}

In \cite{KNO}, we constructed an affine geometric crystal whose ultra-discretization is isomorphic
to a limit of perfect crystals corresponding to each nonexceptional affine type and the Dynkin node 
$r=1$. Imitating it, we introduce the affine geometric crystal structure on $(\bbC^\times)^l$ 
for our cases in Table \ref{tab:cases}. 

Let $\ovl{W}^{r,1}$ be the specialization of the KR module $W^{r,1}$ at $q=1$. $\ovl{W}^{r,1}$ turns out
to be an irreducible $\geh_0$-module. For $x=(x_1,\cd,x_l)\in(\bbC^\times)^l$, set
$v(x)=Y_{i_1}(x_1)\cd Y_{i_l}(x_l)v_0$, where $(i_1,\ldots,i_l)$ is a sequence of $I_0$ appearing in the
reduced expression $s_{i_1}\cdots s_{i_l}$ of $w$ and $v_0$ is a highest weight vector of $\ovl{W}^{r,1}$. 
For the action of $e_i^c$ for $i\ne0$, we borrow the results in \S\ref{subsec:schubert}. Namely,
for $x\in(\bbC^\times)^l$, we define
\[
e_i^c(x)=X,
\]
where $X=(X_1,\ldots,X_l)$ and $X_j$ is given by the same formula as \eqref{eici} with $c_j$ replaced 
by $x_j$. 
To introduce the action of $e_0^c$, we use the Dynkin diagram automorphism $\sigma$ given in 
\S\ref{subsec:KRcrystal}. This $\sigma$ induces an automorphism 
of $\ovl{W}^{r,1}$, which is also denoted by 
$\sigma\colon \ovl{W}^{r,1}\longrightarrow \ovl{W}^{r,1}$.

\begin{prop}  \label{prop:birat}
For $x=(x_1,\ldots,x_l)\in (\bbC^\times)^l$ 
there exists a unique set of rational functions $y(x)=(y_1(x),\cd,y_l(x))\in (\bbC^\times)^l$
and $a(x)$ such that 
\begin{equation} \label{v(y)}
v(y(x))=a(x)\sigma(v(x)). 
\end{equation}
Moreover, except for case (C) and (Dn), the functions $y_j(x)$ are all positive.
\end{prop}
\begin{proof}
Comparing the coefficient of the lowest weight vector $v_0^\vee$ of $\ovl{W}^{r,1}$ on both sides 
of $v(y(x))=a(x)\sigma(v(x))$, we obtain 
\[
1=a(x)\cdot(\text{coefficient of }\sigma^{-1}v_0^\vee\text{ in }v(x)).
\]
This coefficient is equal to $\prod_{i_j=i_1}x_j$ in each case.
Note that $\sigma\varpi_r=-\varpi_{i_1}$. Hence, we have
\[
a(x)=\frac1{\prod_{i_j=i_1}x_j}.
\]

Now recall the definition of $v(x)$. We have 
\[
Y_{i_1}(y_1)\cd Y_{i_l}(y_l)v_0=a(x)\sigma(Y_{i_1}(x_1)\cd Y_{i_l}(x_l)v_0)
\]
with $a(x)$ known. $y_1$ is obtained by comparing the coefficients of the vector of weight
$-\varpi_{i_1}+\alpha_{i_1}$, which is clearly a rational function of $x$. Once $y_1=y_1(x)$ is obtained,
multiply $Y_{i_1}(y_1(x))^{-1}$ from left on both sides. We obtain
\[
Y_{i_2}(y_2)\cd Y_{i_l}(y_l)v_0=a(x)Y_{i_1}(y_1(x))^{-1}\sigma(Y_{i_1}(x_1)\cd Y_{i_l}(x_l)v_0).
\]
By comparing the coefficients of the vector of weight $-\varpi_{i_1}+\alpha_{i_1}+\alpha_{i_2}$, 
we get $y_2(x)$ similarly. We continue this procedure until we get all $y_j(x)$.

Latter claim is checked case-by-case. 
Case (A) was treated in \cite{MN}. Case (B),(D1) were treated in \cite{KNO}. 
Case (E6) and (E7) were checked by computer. 
\end{proof}
We define this automorphism on $(\bbC^\times)^l$ also by $\sigma$.
With this setup, we introduce the action of $e_0^c$ on $(\bbC^\times)^l$ by
\begin{equation} \label{e_0}
e_0^c=\sigma^{-1}\circ e_{\sigma(0)}^c\circ\sigma,\q
\gamma_0= \gamma_{\sigma(0)}\circ\sigma,\q
\veps_0= \veps_{\sigma(0)}\circ\sigma.
\end{equation}
\begin{prop} \label{prop:exp}
For $i\in I_0$, we have 
\[
v(e_i^c(x))=\exp\left(\frac{c-1}{\veps_i(x)}e_i\right)v(x).
\]
Moreover, in the cases except (C) and (Dn), we also have
\[
v(e_0^c(x))=c^{-1}\exp\left(\frac{c-1}{\veps_0(x)}e_0\right)v(x).
\]
\end{prop}
\begin{proof}
The former claim is shown in \cite{Na}. For the latter, from \eqref{e_0}, \eqref{v(y)}, 
$v(\sigma^{-1}(x))=a(\sigma^{-1}(x))^{-1}\sigma^{-1}v(x)$ and the result for $i\in I_0$, we get 
\begin{align*}
v(e_0^c(x))&=v((\sigma^{-1}\circ e_{\sigma(0)}^c\circ\sigma)(x))\\
&=a(\sigma^{-1}(y))^{-1}\sigma^{-1}v(e_{\sigma(0)}^c(\sigma(x))\\
&=a(\sigma^{-1}(y))^{-1}\sigma^{-1}\exp\left(\frac{c-1}{\veps_{\sigma(0)}(\sigma(x))}e_{\sigma(0)}\right)
a(x)\sigma v(x)\\
&=a(x)a(e_0^c(x))^{-1}\exp\left(\frac{c-1}{\veps_0(x)}e_0\right)v(x).
\end{align*}
Here we have set $y=(e_{\sigma(0)}^c\circ\sigma)(x)$. Therefore, we are left to show 
$a(e_0^c(x))/a(x)=c$. This is shown case-by-case. For case (A), see Appendix \ref{app:(A)}.
\end{proof}
\begin{thm} \label{th:affine-geom-cry}
In the cases except (C) and (Dn), $((\bbC^\times)^l,\{e_i,\gamma_i,\veps_i\}_{i\in I})$ defined above becomes an affine geometric crystal.
\end{thm}
\begin{proof}
Case (A) was shown in \cite{MN}. Case (B),(D1) were shown in \cite{KNO}. We consider case (E6).
Among the Verma relations, those which do not contain $e_0^c$ are already shown in \cite{Na}. Those
which contain it are reduced to one of the previous cases by the Dynkin diagram automorphism $\sigma$.
For case (E7), there is only one case that cannot be reduced due to $\sigma^2=\mathrm{id}$, which
is $e_0^ce_7^d=e_7^de_0^c$. But it is true by Proposition \ref{prop:exp} and the fact that Chevalley 
generators $e_0$ and $e_7$ on $\ovl{W}^{r,1}$ commute.
\end{proof}

\subsection{Construction of a decoration function} 
To construct the KR crystal $B^{r,s}$ after ultra-discretization,
we introduce an extra parameter $t\in\bbC^\times$ in our geometric crystal structure.
This new geometric crystal structure does not change $e_i$ but only does for $\gamma_i,\veps_i$.
We define these new functions by
\begin{equation} \label{hat}
\hat{\gamma}_i(x)=t^{\delta_{i,0}-\delta_{i,i_1}}\gamma_i(x),\q \hat{\veps}_i(x)=t^{\delta_{i,i_1}}\veps_i(x),
\q \hat{\vphi}_i(x)=t^{\delta_{i,0}}\vphi_i(x).
\end{equation}
Here $i_1$ is the index of the reduced expression of $w$. 
The last formula is determined by $\hat{\vphi}_i(x)=\hat{\gamma}_i(x)\hat{\veps}_i(x)$.
The reason we introduce the factor $t^{\delta_{i,i_1}}$ (resp. $t^{\delta_{i,0}}$) in $\hat{\veps}_i(x)$
(resp. $\hat{\vphi}_i(x)$)
is that upon ultra-discretization, the origin corresponds to the lowest weight element of the KR
crystal $B^{r,s}$ which should have the value $s\delta_{i,i_1}$ (resp. $s\delta_{i,0}$) for the 
ultra-discretized function of $\hat{\veps}_i$ (resp. $\hat{\vphi}_i$). 

There is a notion known as decoration function for the geometric crystal \cite{BK}. This is a rational function satisfying, in our convention,
\begin{equation} \label{def of dec-func}
F(e_i^c(x))=F(x)+\frac{c-1}{\hat{\veps}_i(x)}+\frac{c^{-1}-1}{\hat{\vphi}_i(x)}.
\end{equation}
Take $w=s_{i_1}\cd s_{i_l}$ as in \S\ref{subsec:KRcrystal} and consider the heap $P_w$ of $w$. 
We define the function $f$ of
$x=(x_1,\ldots,x_l)$ by
\begin{equation} \label{dec-func}
f(x)=\frac{x_1}{t}+\sum_{p\lessdot q}\frac{x_q}{x_p}+\frac1{x_l},
\end{equation}
where the sum $\sum_{p\lessdot q}$ is taken over all pairs $(p,q)$ such that $q$ covers $p$ in the
poset $P_w$. 

\begin{thm} \label{th:main}
The function $f(x)$ satisfies \eqref{def of dec-func} for $i\ne0$.
\end{thm}

For the proof, we need the following lemma, which can be checked by looking at the Hasse diagram
of $P_w$ in Appendix \ref{app:minuscule-heaps}.

\begin{lem} \label{lem:for-thm}
Let ${\bf i}=(i_1,\ldots,i_l)$ be a sequence such that $w=s_{i_1}\cdots s_{i_l}$. Take any $i$ from 
$I_0$.
\be
\item
Suppose $p$ is minimal (resp. maximal) such that $i_p=i$. Then, there is only one $a$ such that
$a<p$ (resp. $p<a$) and $a_{i_a,i}\ne0$ except when $p=1$ (resp. $p=l$).
\item
Suppose $i_p=i_q=i$ and there is no $a$ such that $p<a<q$ and $i_a=i$. 
Then we have $\sharp\{a\mid p<a<q,a_{i_a,i}\ne0\}=2$ or $1$. 
The latter case occurs only when $a_{i_a,i}=-2$, namely, when (B), $i=n-1,i_a=n$ and (C), $i=n,i_a=n-1$.
\ee
\end{lem}

\begin{proof}[Proof of the theorem]
Suppose $\{a\mid i_a=i\}=\{p_1<p_2<\cd<p_k\}$. We first prove
the case when $\sharp\{a\mid p<a<q,a_{i_a,i}\ne0\}=2$ in Lemma \ref{lem:for-thm}\,(2). Let $q_j,q'_j$ be
such that $p_j<q_j,q'_j<p_{j+1}$ and $a_{i_{q_j},i}=a_{i_{q'_j},i}=-1$ for $j=1,\ldots,k-1$. Let $q_0$ be such
that $q_0<p_1$ and $a_{i_{q_0},i}=-1$. From Lemma \ref{lem:for-thm}\,(1), we know there is only one 
such $q_0$ unless $p_1=1$. If $p_1=1$, then we understand $x_{q_0}=t$. Similarly, let 
$q_k$ be such that $p_k<q_k$ and $a_{i_{q_k},i}=-1$. Again, there is only one such $q_k$ unless 
$p_k=l$. If $p_k=l$, then we understand $x_{q_k}=1$.

From \eqref{eici}, we have
\begin{align} \label{fX-fx}
f(e_i^c&(x))-f(x)=\frac{X_{p_1}}{x_{q_0}}-\frac{x_{p_1}}{x_{q_0}} \\
&+\sum_{j=1}^{k-1}\left\{\left(\frac{x_{q_j}}{X_{p_j}}+\frac{x_{q'_j}}{X_{p_j}}
-\frac{x_{q_j}}{x_{p_j}}-\frac{x_{q'_j}}{x_{p_j}}\right)
+\left(\frac{X_{p_{j+1}}}{x_{q_j}}+\frac{X_{p_{j+1}}}{X_{q'_j}}-\frac{x_{p_{j+1}}}{x_{q_j}}-\frac{x_{p_{j+1}}}{x_{q'_j}}
\right)\right\} \nonumber \\
&+\frac{x_{q_k}}{X_{p_k}}-\frac{x_{q_k}}{x_{p_k}}.\nonumber
\end{align}
Here we have set $X=e_i^c(x)$. Note that $X_j=x_j$ unless $i_j=i$. 
Set 
\[
\beta_m=\frac1{x_1^{a_{i_1.i}}\cd x_{m-1}^{a_{i_{m-1},i}}x_m}.
\]
Since 
\begin{equation*} 
\frac{X_p}{x_q}-\frac{x_p}{x_q}=\frac{x_p}{x_q}\frac{(c-1)\beta_p}{\sum_m^*c^{\theta(m<p)}\beta_m},\q
\frac{x_q}{X_p}-\frac{x_q}{x_p}=\frac{x_q}{x_p}\frac{(1-c)\beta_p}{\sum_m^*c^{\theta(m\le p)}\beta_m},
\end{equation*}
the terms inside $\{\q\}$ in the right hand side of \eqref{fX-fx} reduces to 
\[
(1-c)\frac{\left(\frac{x_{q_j}}{x_{p_j}}+\frac{x_{q'_j}}{x_{p_j}}\right)\beta_{p_j}-\left(\frac{x_{p_{j+1}}}{x_{q_j}}+\frac{x_{p_{j+1}}}{x_{q'_j}}\right)\beta_{p_{j+1}}}
{\sum_m^*c^{\theta(m\le p_j)}\beta_m}.
\]
Here the sum $\sum_m^*$ is taken over all $m$ such that $i_m=i$. Since 
\begin{equation} \label{ratio}
\left(\frac{x_{q_j}}{x_{p_j}}+\frac{x_{q'_j}}{x_{p_j}}\right)\Bigg/\left(\frac{x_{p_{j+1}}}{x_{q_j}}+\frac{x_{p_{j+1}}}{x_{q'_j}}\right)
=\frac{x_{q_j}x_{q'_j}}{x_{p_j}x_{p_{j+1}}}=\frac{\beta_{p_{j+1}}}{\beta_{p_j}},
\end{equation}
one has $\{\q\}=0$. Hence, we are left to show 
\begin{equation} \label{X/x}
\frac{X_{p_1}}{x_{q_0}}-\frac{x_{p_1}}{x_{q_0}}=\frac{c-1}{\hat{\veps}_i(x)},\q \frac{x_{q_k}}{X_{p_k}}-\frac{x_{q_k}}{x_{p_k}}=\frac{c^{-1}-1}{\hat{\vphi}_i(x)}.
\end{equation}
Note that when $p=p_1$, $\sum_m^*c^{\theta(m<p)}\beta_m=\sum_m^*\beta_m=\veps_i(x)$.
The left hand side of the first equation in \eqref{X/x} is reduced to 
\[
\frac{x_{p_1}}{x_{q_0}}\frac{(c-1)\beta_{p_1}}{\veps_i(x)}.
\]
Since $x_{q_0}=t,\beta_{p_1}=1/x_{p_1}$ if $p_1=1$ and $\beta_{p_1}=x_{q_0}/x_{p_1}$ otherwise, we obtain the result. The second 
equation is similar.

There is also the case when $\sharp\{a\mid p<a<q,a_{i_a,i}\ne0\}=1$. This occurs when $a_{i_a,i}=-2$.
Since there is only one $q_j$ between $p_j$ and $p_{j+1}$, the counterpart of \eqref{X/x} becomes
\[ 
f(e_i^c(x))-f(x)=\frac{X_{p_1}}{x_{q_0}}-\frac{x_{p_1}}{x_{q_0}}
+\sum_{j=1}^{k-1}\left\{\left(\frac{x_{q_j}}{X_{p_j}}-\frac{x_{q_j}}{x_{p_j}}\right)
+\left(\frac{X_{p_{j+1}}}{x_{q_j}}-\frac{x_{p_{j+1}}}{x_{q_j}}
\right)\right\}+\frac{x_{q_k}}{X_{p_k}}-\frac{x_{q_k}}{x_{p_k}}.
\]
Then, the counterpart of \eqref{ratio} changes to 
\[
\frac{x_{q_j}}{x_{p_j}}\Bigg/\frac{x_{p_{j+1}}}{x_{q_j}}
=\frac{x_{q_j}^2}{x_{p_j}x_{p_{j+1}}}=\frac{\beta_{p_{j+1}}}{\beta_{p_j}},
\]
and one has $\{\q\}=0$ again. The counterpart of \eqref{X/x} is similar.
\end{proof}

For $x\in(\bbC^\times)^l$, define the mapping $\eta_t$ by $\eta_t(x)=t\cdot x$. $\eta_t$
multiplies $t$ on each component and set $\hat{\sigma}=\eta_t\circ\sigma$. 
For the proof of the second claim of the subsequent theorem, we need the following lemma.
It justifies the definition of \eqref{hat}.
\begin{lem} \label{lem:for-thm2}
\be
\item $e_i^c$ commutes with $\eta_t$ for $i\ne0$.
\item $\hat{\veps}_0=\hat{\veps}_{\sigma(0)}\circ\hat{\sigma},
\hat{\vphi}_0=\hat{\vphi}_{\sigma(0)}\circ\hat{\sigma}$.
\ee
\end{lem}

\begin{proof}
(1) follows from \eqref{eici}. (2) is reduced to show $\veps_r\circ\eta_t=t^{-\delta_{r,i_1}}\veps_r,
\vphi_r\circ\eta_t=t\vphi_r$. Note that $\sigma(0)=r=i_l$. They are shown from 
\eqref{eps-gamma},\eqref{phi} and Lemma \ref{lem:for-thm}.
\end{proof}

\begin{thm} \label{th:main2}
In the cases except (C) and (Dn), we have
\[
f\circ\hat{\sigma}=f.
\]
In particular, we have 
\[
f(e_0^c(x))=f(x)+\frac{c-1}{\hat{\veps}_0(x)}+\frac{c^{-1}-1}{\hat{\vphi}_0(x)}.
\]
\end{thm}

\begin{proof}
The proof of the first claim is given in Appendix \ref{app:(ABD1)} via case-by-case check for case 
(A),(B),(D1) and checked by computer for case (E6),(E7). Here we
prove the second claim by assuming the first. By this property and Lemma \ref{lem:for-thm2},
\begin{align*}
f(e_0^c(x))&=f((\hat{\sigma}^{-1}\circ e_{\sigma(0)}^c\circ\hat{\sigma})(x))
=f(e_{\sigma(0)}^c(\hat{\sigma}(x))) \\
&=f(\hat{\sigma}(x))+\frac{c-1}{\hat{\veps}_{\sigma(0)}(\hat{\sigma}(x))}
+\frac{c^{-1}-1}{\hat{\vphi}_{\sigma(0)}(\hat{\sigma}(x))} \\
&=f(x)+\frac{c-1}{\hat{\veps}_0(x)}+\frac{c^{-1}-1}{\hat{\vphi}_0(x)}.
\end{align*}
\end{proof}

\subsection{Ultra-discretization}

Except for case (C) and (Dn), we have a positive geometric crystal 
$((\bbC^\times)^l\times\bbC^\times,\{e_i,\hat{\gamma}_i,\hat{\veps}_i\}_{i\in I})$ 
with decoration function $f$, where $l$ is the length of $w$ and 
$\bbC^\times$ is the space where the extra parameter $t$ belongs.
Hence, in this subsection, we exclude the case (C) and (Dn).
From a positive geometric crystal, one can construct a Kashiwara crystal on a subset of 
$\bbZ^l\times\bbZ$. 
Let $\UD$ be the ultra-discretization functor and set
$\UD(e_i)=\tilde{e}_i,\UD(\hat{\gamma}_i)=\wt_i,\UD(\hat{\veps}_i)=\tilde{\veps}_i,\UD(f)=\tilde{f}$.
Corresponding to the variables $x,c,t$ ($x\in(\bbC^\times)^l,c,t\in\bbC^\times$) 
for $e_i,\hat{\gamma}_i,\hat{\veps}_i$ and $f$, we use $z,m,s$ 
($z\in\bbZ^l,m,s\in\bbZ$) for $\tilde{e}_i,\tilde{\gamma}_i,\tilde{\veps}_i$ and $\tilde{f}$. 
We further set $\tilde{\vphi}_i=\tilde{\gamma}_i+\tilde{\veps}_i$ in response to
$\hat{\vphi}_i=\hat{\gamma}_i\hat{\veps}_i$ and $\tilde{f}_i^m=\tilde{e}_i^{-m}$ for a positive integer $m$.
By $\UD$, positive rational functions become piecewise linear functions via the following 
replacements of operations.
\[
x\times y\mapsto x+y,\q \frac{x}{y}\mapsto x-y,\q x+y\mapsto \max(x,y).
\]

Define
\[
B_s=\{z=(z_1,\ldots,z_l)\in\bbZ^l\mid \tilde{f}\le0\}.
\]
From \eqref{dec-func}, $\tilde{f}\le0$ is equivalent to the following set of inequalities.
\[
s\ge z_1,\q z_p\ge z_q\;(p\lessdot q),\q z_l\ge0.
\]
On $B_s$ we redefine the actions of $\tilde{e}_i,\tilde{f}_i$ by imposing
$\tilde{e}_iz=0$ or $\tilde{f}_iz=0$ if the left hand side does not belong to $B_s$.
Then $B_s$ becomes a normal crystal where the functions $\tilde{\veps}_i,\tilde{\vphi}_i$ are 
identified as 
\[
\tilde{\veps}_i(z)=\max\{k\ge0\mid \tilde{e}_i^k z\ne0\},\q
\tilde{\vphi}_i(z)=\max\{k\ge0\mid \tilde{f}_i^k z\ne0\}.
\]
We show that $B_s$ is the KR crystal corresponding to the node $r$ of the Langlands dual 
Lie algebra $\geh^L$. $B_1$ is identified as the KR crystal $B^{r,1}$ for $\geh^L$.
For exceptional cases (E6) and (E7), see \cite{OS,BS} for them.
In particular, $B_1\simeq B(\varpi_r)$ as $U_q(\geh^L_0)$-crystals.

\begin{prop} \label{prop:B1}
Let $z\in B_1$ and $\tilde e_iz\ne0$ for $i\ne0$. Suppose the $m$-th component changes from
$0$ to $1$ by the application of $\tilde e_i$. Let $p_j,q_j,q'_j$ be as in the proof of Theorem
\ref{th:main}. In the case when there is only one $q_j$, we do not consider $q'_j$. 
Then there exists $j_0$ $(1\le j_0\le k)$ such that $p_{j_0}=m,z_m=0$ and 
$z_{p_j}=z_{q_j}(=z_{q'_j})=1$ for $1\le j<j_0$.
\end{prop}

\begin{thm} \label{th:KR}
$B_s$ is isomorphic to $B(s\varpi_r)$ as $U_q(\geh^L_0)$-crystals.
\end{thm}

For the proof, we use the map $\mathrm{sp}$ given by 
\[
\mathrm{sp}:B_s\longrightarrow B_1\times B_{s-1};\q z\mapsto z'\ot(z-z'),
\]
where $z'=(\min(z_i,1))$ and $z-z'$ is the subtraction as vectors.
From the definition, it is not difficult to see this map is well-defined. Consider the following
composition of maps.
\[
B_s\overset{\Phi}{\longrightarrow} B_1\times B_1\times\cd\times B_1
\overset{\Psi}{\longrightarrow} B_s
\]
where the middle set is the $s$ fold product, $\Phi$ is given by iterating $\mathrm{sp}$
$(s-1)$ times on the right component and $\Psi$ is given by summing up all components,
namely, if $(z^{(1)},\ldots,z^{(s)})$ is an element of the middle set, we define 
$\Psi((z^{(1)},\ldots,z^{(s)}))=\sum_{j=1}^s z^{(j)}$. Since $\Psi\circ\Phi=\mathrm{id}$, $\Psi$ is 
a bijection from $\mathcal{B}_s:=\mathrm{Im}\,\Phi$ to $B_s$. Then we have
\begin{equation} \label{adj-cond}
\mathcal{B}_s=\{(z^{(1)},\ldots,z^{(s)})\mid z^{(j)}\ge z^{(j+1)}\text{ for }j=1,\ldots,s-1\}.
\end{equation}
Here for $z,z'\in B_1$, $z\ge z'$ means that the same inequality holds for all components.

Next, we see $\mathcal{B}_s$ is isomorphic to $B(s\varpi_r)$ as $U_q(\geh^L_0)$ crystals.
Consider $\mathcal{B}_2$ as a 
subset of the tensor product crystal $B_1\ot B_1$. Here we use the tensor product rule
opposite to the usual one, where the action of $\tilde e_i$ and $\tilde{\veps}_i$ are given as follows.
\begin{align}
\tilde e_i(b_1\otimes b_2)&=\left\{\begin{array}{ll}
\tilde e_ib_1\otimes b_2&
{\rm if}\;\tilde{\veps}_i(b_1)>\tilde{\vphi}_i(b_2), \label{e-tensor}\\
b_1\otimes \tilde e_ib_2
&{\rm if}\;\tilde{\veps}_i(b_1)\leq\tilde{\vphi}_i(b_2),
\end{array}\right.\\
\tilde{\veps}_i(b_1\ot b_2)&=(\tilde{\veps}_i(b_1)-\tilde{\vphi}_i(b_2))_++\tilde{\veps}_i(b_2). \label{eps-tensor}
\end{align}
Here $(m)_+=\max(m,0)$. Under this tensor product rule, we shall show $\mathcal{B}_2\simeq 
B(2\varpi_r)$. First, note that ${\bf 0}\ot{\bf 0}\in\mathcal{B}_2$. Next, we show, if $z^{(1)}
\ot z^{(2)}\in\mathcal{B}_2$ and $\tilde{\veps}_i(z^{(1)}\ot z^{(2)})>0$, then $\tilde e_i(z^{(1)}\ot z^{(2)})\in
\mathcal{B}_2$. Noting that $\tilde{\veps}_i(z^{(j)})+\tilde{\vphi}_i(z^{(j)})\le1$ for $j=1,2$, $\tilde{\veps}_i(z^{(1)}\ot z^{(2)})>0$
implies either 
\be
\item[(i)] $\tilde{\veps}_i(z^{(1)})=1,\tilde{\vphi}_i(z^{(2)})=0$ and $\tilde e_i(z^{(1)}\ot z^{(2)})=\tilde e_iz^{(1)}\ot z^{(2)}$, or
\item[(ii)] $\tilde{\veps}_i(z^{(1)})=0,\tilde{\vphi}_i(z^{(2)})=0$ and $\tilde e_i(z^{(1)}\ot z^{(2)})=z^{(1)}\ot\tilde e_iz^{(2)}$.
\ee
In case (i), there exists an integer $a$ ($1\le a\le l$) such that $z^{(1)}_a=0$ and 
$(\tilde e_iz^{(1)})_a=1$. Then $z^{(1)}\ot z^{(2)}\in\mathcal{B}_2$ implies $z^{(2)}_a=0$ and hence
$\tilde e_i(z^{(1)}\ot z^{(2)})\in\mathcal{B}_2$. In case (ii), $\tilde{\veps}_i(z^{(1)}\ot z^{(2)})>0$ implies 
$\tilde{\veps}_i(z^{(2)})=1$. Then, there exists an integer $a$ ($1\le a\le l$) such that 
$z^{(1)}_a=1,z^{(2)}_a=0$ and $(\tilde e_i z^{(2)})_a=1$. Hence, $z^{(1)}\ot z^{(2)}\in\mathcal{B}_2$
implies $\tilde e_i(z^{(1)}\ot z^{(2)})\in\mathcal{B}_2$ again. 
Therefore, we have $\mathcal{B}_2\simeq B(2\varpi_r)$. 
$\mathcal{B}_s\simeq B(s\varpi_r)$ for arbitrary $s\,(\ge2)$ follows from the result for $s=2$ and 
the characterization of $\mathcal{B}_s$ in \eqref{adj-cond} by \cite[Propositon 2.2.1]{KN}.

The remaining task to prove Theorem \ref{th:KR} is to show 
$\Psi|_{\mathcal{B}_s}:\mathcal{B}_s\rightarrow B_s$ commutes with $\tilde e_i$ for $i\ne0$.
To show this, it is sufficient to check that if $0$ changes to $1$ in the $m_0$-th component
of $z^{(j_0)}$ for some $j_0$ ($1\le j_0\le s$) by the application of $\tilde e_i$, 
then the sum $\sum_j z^{(j)}$ is added by ${\bf e}_{m_0}$, the $m_0$-th standard basis vector. 
To see this, we write down the formula of the
action of $\tilde e_i$ by ultra-discretizing \eqref{eici} and then setting the corresponding variable of $c$
to be $1$,
\begin{equation} \label{X-x}
X_j-x_j=\max_{1\le m\le l,i_m=i}(\theta(m\le j)-B_m)-\max_{1\le m\le l,i_m=i}(\theta(m<j)-B_m),
\end{equation}
where $B_m=\sum_{k=1}^{m-1}a_{i_k,i}x_k+x_m$.
Suppose $\{m\mid i_m=i\}=\{p_1<p_2<\cd<p_k\}$.
The right hand side of \eqref{X-x} takes values in $\{0,1\}$ and takes $1$ if and only if 
\[
\max(-B_{p_1},\ldots,-B_{p_{j-1}})<-B_{p_j}\ge\max(-B_{p_{j+1}},\ldots,-B_{p_k})
\]
or equivalently
\[
\min(B_{p_1},\ldots,B_{p_{j-1}})>B_{p_j}\le\min(B_{p_{j+1}},\ldots,B_{p_k})
\]
with $p_j=m_0$. This inequality follows from \eqref{adj-cond} and Proposition \ref{prop:B1}.
The proof of Theorem \ref{th:KR} is completed.

\begin{rem}
Once Theorem \ref{th:KR} is established. The affine crystal that is stable under the Dynkin diagram
automorphism is identified as the KR crystal due to its existence and uniqueness.
See \cite{JS,BS} for the exceptional cases.
\end{rem}

\appendix

\section{Cominuscule heaps}
\label{app:minuscule-heaps}
The following diagrams are adapted from \cite{RS}. The node numbering follows the Dynkin diagrams in \S\ref{subsec:irr-KR}, with the affine node $0$ omitted. The heaps are displayed with the vertical orientation so that upper one is greater, and each heap vertex is labelled $k_i$, where $k$ is the position, counted from left to right, of $s_i$ in the corresponding reduced expression for $w$ in \S\ref{subsec:KRcrystal}. For the additional symmetric cases, the corresponding Dynkin diagram automorphism is applied.

\begin{figure}[htbp]
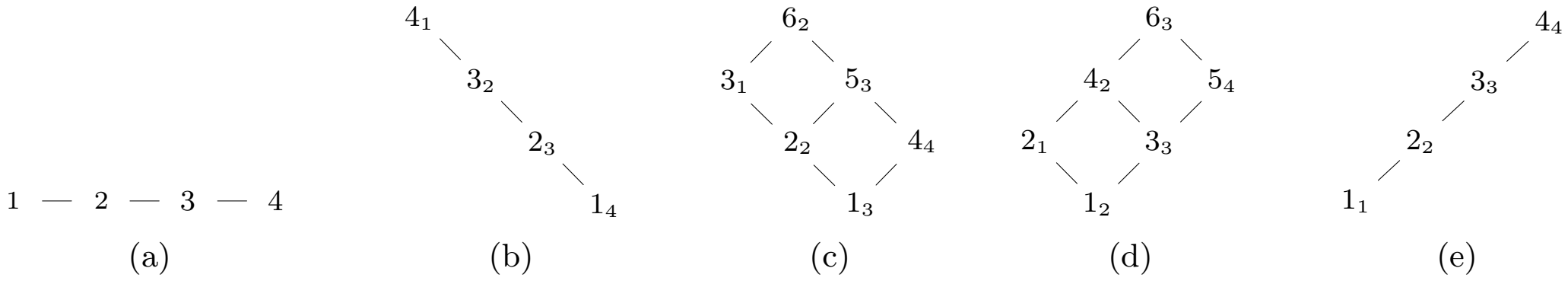

\centering
\RushShiFigureFour[scale=0.90,transform shape]
\caption{Dynkin diagram of $A_4$ and heaps corresponding, from left to right, to $\varpi_{1}$, $\varpi_{2}$, $\varpi_{3}$, $\varpi_{4}$.}
\label{fig:minuscule-a4}
\end{figure}

\begin{figure}[htbp]
\centering
\RushShiFigureSix[scale=0.90,transform shape]
\caption{Dynkin diagram of $B_5$ and heaps corresponding, from left to right, to $\varpi_{1}$.}
\label{fig:minuscule-b5}
\end{figure}

\begin{figure}[htbp]
\centering
\RushShiFigureFive[scale=0.90,transform shape]
\caption{Dynkin diagram of $C_4$ and heaps corresponding, from left to right, to $\varpi_{4}$.}
\label{fig:minuscule-c4}
\end{figure}

\begin{figure}[htbp]
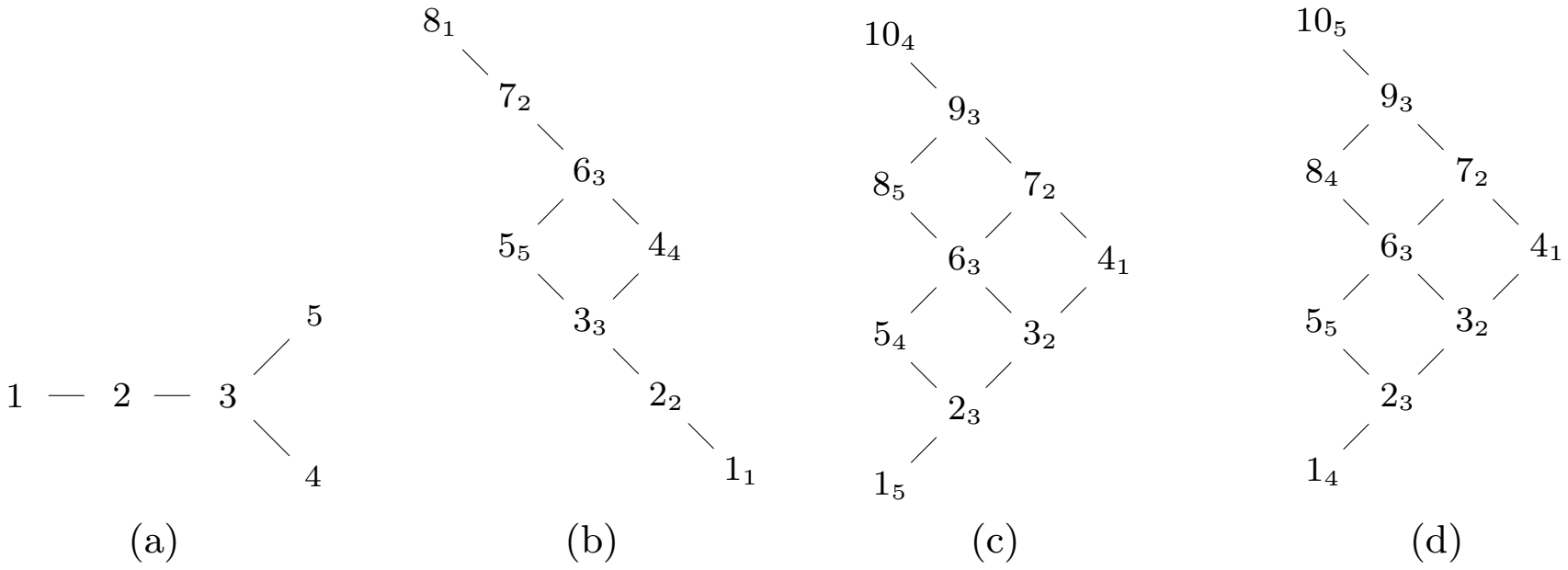

\centering
\RushShiFigureSeven[scale=0.90,transform shape]
\caption{Dynkin diagram of $D_5$ and heaps corresponding, from left to right, to $\varpi_{1}$, $\varpi_{4}$, $\varpi_{5}$.}
\label{fig:minuscule-d5}
\end{figure}

\begin{figure}[htbp]
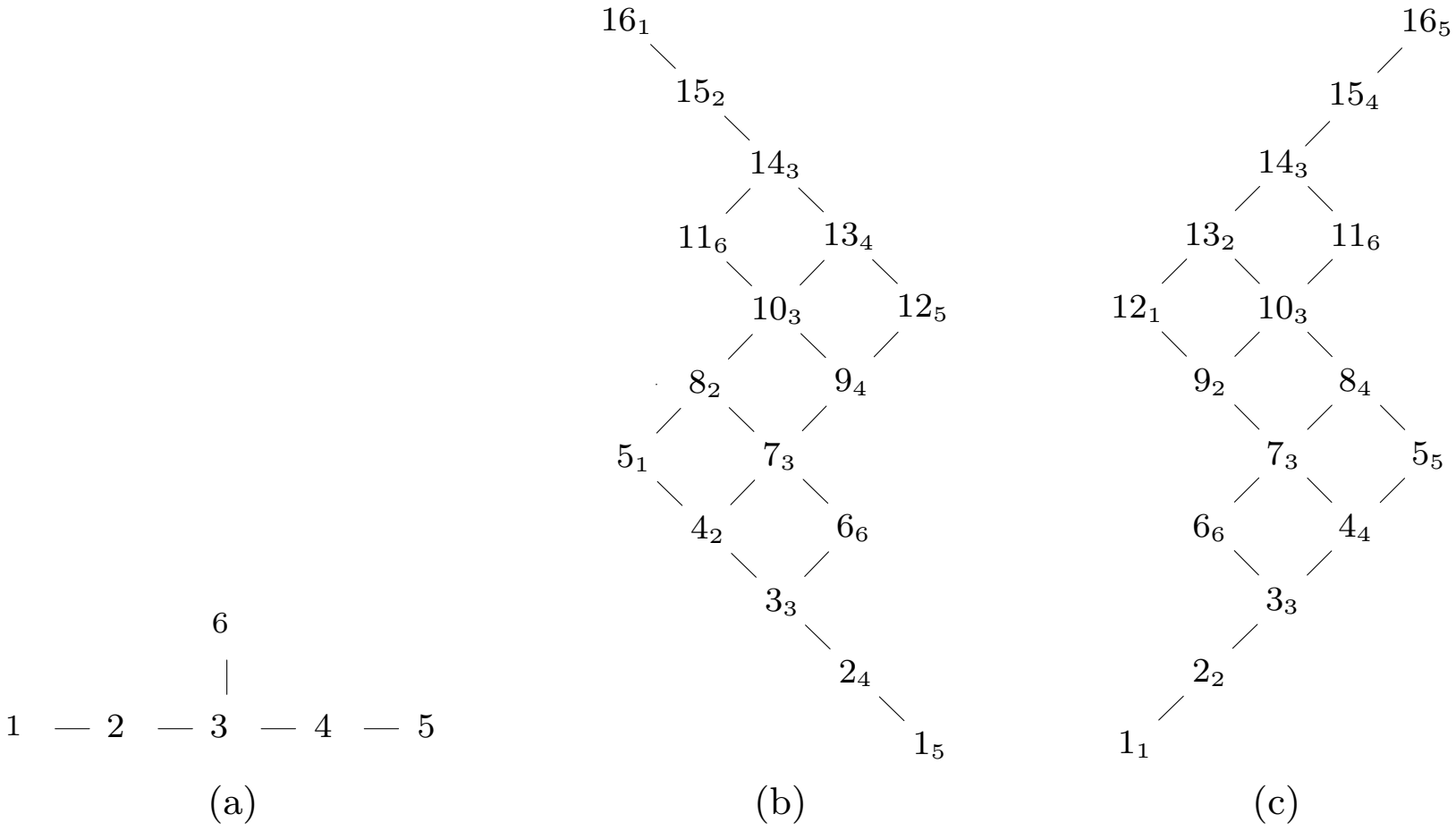

\centering
\RushShiFigureEight[scale=0.90,transform shape]
\caption{Dynkin diagram of $E_6$ and heaps corresponding, from left to right, to $\varpi_{1}$, $\varpi_{5}$.}
\label{fig:minuscule-e6}
\end{figure}

\begin{figure}[htbp]
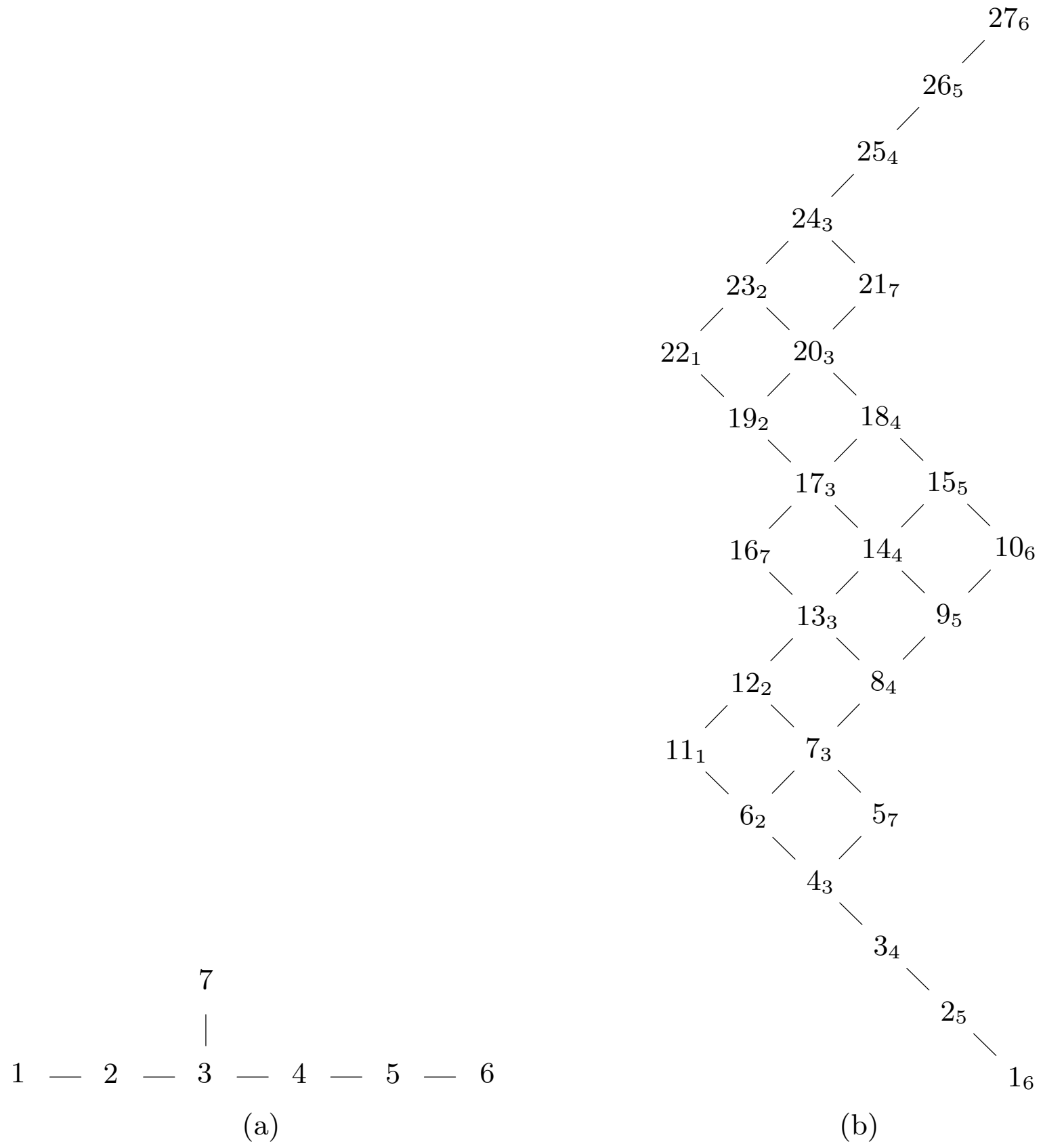

\centering
\RushShiFigureNine[scale=0.90,transform shape]
\caption{Dynkin diagram of $E_7$ and heaps corresponding, from left to right, to $\varpi_{6}$.}
\label{fig:minuscule-e7}
\end{figure}

\clearpage

\section{Case (A),(B),(D1)} \label{app:(ABD1)}
In this appendix, we give the explicit forms of the decoration functions for case (A), (B) and (D1).

\subsection{Case (A)} \label{app:(A)}
$\geh=\geh^L=A_n^{(1)}$.

Theorem \ref{th:affine-geom-cry} is proved for all $r$ in \cite{MN}. 
See also \cite{F} for the description of the affine geometric crystal structure on the Grassmannian.
We establish the correspondence between our notations and those in \cite{F} to see 
that the corresponding results are already shown there. To relate to our results, we need to consider
the Grassmannian $\mathrm{Gr}(n+1,r')$ ($r'=n+1-r$).
Another differences is the ultra-discretization or tropicalization therein. In \cite{F}, the authorr uses 
\[
x\times y\mapsto x+y,\q \frac{x}{y}\mapsto x-y,\q x+y\mapsto \min(x,y)
\]
for the replacements of operations. Since $\min(x,y)=-\max(-x,-y)$, this change amounts to 
replacing variables with their inverse in the formulas in the geometric crystal side. 
Associated to the sequence ${\bf i}=(r',r'-1,\ldots,1,r'+1,r',\ldots,2,\ldots,n,n-1,\ldots,r)$ for $w$,
we define $x=(x_{1,r'},x_{1,r'-1},\ldots,x_{1,1},x_{2,r'+1},x_{2,r'},\ldots,x_{2,2},\ldots,x_{r,n},x_{r,n-1},\ldots,x_{r,r})$.
Then these variables $x_{ij}$ ($1\le i\le r,i\le j\le i+r'-1$) should be compared to $1/X_{ij}$ in \cite{F}.
Note that $r$ corresponds to $k$ therein. The decoration function $f$ is given in \cite[(5.3)]{F}
with the variables $X_{ij}$, which is rewritten with our variables as
\[
f(x)=\frac{x_{1,r'}}{t}+\sum_{1\le i\le r\atop i+1\le j\le i+r'-1}\frac{x_{i,j-1}}{x_{i,j}}
+\sum_{1\le i\le r-1\atop i\le j\le i+r'-1}\frac{x_{i+1,j+1}}{x_{i,j}}+\frac1{x_{r,r}}. 
\]
This formula agrees with \eqref{dec-func}.

\begin{ex}
\be

\item When $r=1$, one can neglect the first index and set $x=(x_n,\ldots,x_2,x_1)$. Then we have
\[
f(x)=\dfrac{x_n}{t}+\dfrac{x_{n-1}}{x_n}+\cdots+\dfrac{x_1}{x_2}+\frac1{x_1}.
\]

\item When $r=2,n=4$, we have $x=(x_{13},x_{12},x_{11},x_{24},x_{23},x_{22})$ and
\[
f(x)=\dfrac{x_{13}}{t}+\dfrac{x_{11}}{x_{12}}+\dfrac{x_{12}}{x_{13}}+\dfrac{x_{22}}{x_{23}}+\dfrac{x_{23}}{x_{24}}
+\dfrac{x_{22}}{x_{11}}+\dfrac{x_{23}}{x_{12}}+\dfrac{x_{24}}{x_{13}}+\frac1{x_{22}}.
\]

\ee
\end{ex}
In the proof of Proposition \ref{prop:exp}, we needed to show $a(e_0^c(x))/a(x)=c$. In the notation
of \cite{F}, this is equivalent to showing 
\[
\prod_{j=1}^{\min(k,n-k)}\frac{X'_{jk}}{X_{jk}}=c^{-1}
\]
where $X_{ij}$ is given in \cite[Propositon 4.3]{F} with $k$ replaced by $n-k$ and $X'_{ij}$ is equal to
$X_{ij}$ with $M$ replaced by $M'=e_0^c(M)$. See \cite[Definition 3.7]{F}. This identity is readily checked.

The first claim of Theorem \ref{th:main2} is also proven in \cite{F}. Our $\hat{\sigma}$ corresponds
to $\mathrm{PR}^{-r'}$ and shown in Lemma 3.11\,(4) therein.

\subsection{Case (B)}

$\geh=B_n^{(1)},\geh^L=A_{2n-1}^{(2)},r=1$.

In this case, we have ${\bf i}=(1,2,\ldots,n,n-1,\ldots,1),
x=(x_1,x_2,\ldots,x_n,\xb_{n-1},\ldots,\xb_1),\sigma(x)=\frac1{x_1\xb_1}x$, and
\[
f(x)=\dfrac{x_1}{t}+\dfrac{x_2}{x_1}+\cdots
+\dfrac{x_n}{x_{n-1}}+\dfrac{\xb_{n-1}}{x_n}+\dfrac{\xb_{n-2}}{\xb_{n-1}}+\cdots+\dfrac{\xb_1}{\xb_2}+\frac1{\xb_1}.
\]
$f=f\circ\hat{\sigma}$ is readily checked.

\subsection{Case (D1)}

$\geh=\geh^L=D_n^{(1)},r=1$.

In this case, we have ${\bf i}=(1,2,\ldots,n,n-2,\ldots,1),
x=(x_1,x_2,\ldots,x_n,\xb_{n-2},\xb_{n-3}\ldots,\xb_1)$ and 
\begin{align*}
\sigma(x)&=\frac1{x_1\xb_1}(x_1,x_2,\ldots,x_{n-2},x_n,x_{n-1},\xb_{n-2},\ldots,\xb_1),\\
f(x)&=\dfrac{x_1}{t}+\dfrac{x_2}{x_1}+\cdots+\dfrac{x_{n-1}}{x_{n-2}}+\dfrac{x_n}{x_{n-2}}
+\dfrac{\xb_{n-2}}{x_n}+\dfrac{\xb_{n-2}}{x_{n-1}}+\cdots+\dfrac{\xb_1}{\xb_2}+\frac1{\xb_1}.
\end{align*}
$f=f\circ\hat{\sigma}$ is readily checked.

\end{document}